\documentclass[11pt]{article}
\usepackage[a4paper,margin=28mm]{geometry}
\usepackage{booktabs,microtype,amsmath,amssymb,amsthm,mathtools,hyperref,xurl}
\hypersetup{colorlinks=true,linkcolor=black,citecolor=black,urlcolor=black,
 pdftitle={Positively curved metrics on S2 x S2 and their local moduli},
 pdfauthor={Shaoqiang Deng, Zhiguang Hu, Jifu Li}}
\newtheorem{theorem}{Theorem}[section]
\newtheorem{lemma}[theorem]{Lemma}
\newtheorem{proposition}[theorem]{Proposition}
\newtheorem{corollary}[theorem]{Corollary}
\theoremstyle{definition}

\theoremstyle{remark}
\newtheorem{remark}[theorem]{Remark}
\numberwithin{equation}{section}
\newcommand{\sym}{\operatorname{sym}}
\newcommand{\Gr}{\operatorname{Gr}}
\newcommand{\CM}{\mathrm{CM}}
\newcommand{\calR}{\mathcal R}
\newcommand{\Bcal}{\mathcal B}
\newcommand{\Kcal}{\mathcal K}
\newcommand{\R}{\mathbb R}\newcommand{\Z}{\mathbb Z}
\newcommand{\Lie}{\mathcal L}
\newcommand{\M}{\mathcal M}
\newcommand{\iso}{\operatorname{Isom}}\newcommand{\dif}{\operatorname{Diff}}
\newcommand{\odd}{\mathrm{odd}}
\newcommand{\RP}{\mathbb {RP}}

\newcommand{\dd}{\mathrm d}

\title{\vspace{-7mm}Positively curved metrics on $S^2\times S^2$\\
and their local moduli\thanks{Supported by NSFC (no.\ 12131012).}}
\author{Shaoqiang Deng$^1$ \and Zhiguang Hu$^2$ \and Jifu Li$^3$}
\date{}
\begin{document}
\maketitle\vspace{-8mm}
\begin{center}\small
\begin{minipage}{.98\textwidth}\centering
$^1$School of Mathematical Sciences and LPMC, Nankai University,\\
Tianjin 300071, P.R. China\par\smallskip
$^2$College of Mathematics, Tianjin Normal University,\\
Tianjin 300387, P.R. China\par\smallskip
$^3$School of Mathematical Sciences, Tianjin University of Technology,\\
Tianjin 300384, China
\end{minipage}
\end{center}
\begin{abstract}
We study deformations of the Cheeger--M\"uter metric on $S^2\times S^2$.
For a prescribed pair of first and second variations we prove that the
Poisson equation for making the third curvature coefficient constant
has no rational solution.
We obtain a rational tensor with the required curvature by means of
seven rotations. We then construct a family of real analytic metrics
of positive sectional curvature and determine all the homotheties
between its members. The family induces an embedding of a cone in
the closure of the moduli space. The full group of isometries of a
metric away from the vertex is either trivial or of order two.
As an application we obtain real projective spaces of arbitrarily
large dimension in the part of the moduli space consisting of metrics
with trivial isometry group.
\end{abstract}
\section{Introduction}\label{sec:introduction}

Let $M$ be a compact differentiable manifold and $g$ a Riemannian
metric on $M$. We call two metrics $g$ and $g'$ homothetic if
$g=a\varphi^*g'$ for some diffeomorphism $\varphi$ of $M$ and some
positive constant $a$. Suppose that $g$ has nonnegative sectional
curvature and admits a deformation into metrics of positive sectional
curvature. It is natural to ask how many mutually nonhomothetic
metrics can be obtained by such a deformation and what their full
groups of isometries are.

In this paper we consider these questions for $S^2\times S^2$.
The problem of the existence of a Riemannian metric of positive
sectional curvature on this manifold goes back to Hopf.
An important metric in the study of this problem is obtained by
applying the deformation of Cheeger \cite{Cheeger,M} to the product
metric with respect to the diagonal action of $SO(3)$. Bettiol
\cite{Bettiol} used a further conformal change to obtain positive
biorthogonal curvature. Recently Brendle and Hung \cite{BH} have
constructed a metric of positive sectional curvature by a deformation
of order three. Other constructions have been given by Burago and
Qiu \cite{BQ}, Cavenaghi, Georgiev and Speran\c ca \cite{CGS},
Fang and Wu \cite{FW}, and Li and Petersen \cite{LP}.

We first consider a question arising in the construction of Brendle
and Hung. The second variation of the minimum of the curvature in
the normal directions to the set of zero planes vanishes along the
tangent planes of a flat torus $\Sigma$. To make the third variation
constant on $\Sigma$, Brendle and Hung solve a Poisson equation.
Suppose the first two tensors are rational in the ambient
coordinates. Can one make the third coefficient constant by a
rational tensor? For our choice of the first two tensors this is
possible, although the scalar equation has no rational solution.

We first describe the data needed to state the results. Put
$M=S^2\times S^2$, let $q$ be the product of the unit round metrics,
and let $h=\tfrac12g_{\mathrm{CM},1}$. A point of $M$ is denoted by
$(p,r)$. For a constant vector $w\in\mathbb R^3$, write
\[
 K_w=(w\times p,w\times r),\qquad
 J_w=(w\times p,-w\times r).
\]
In the definition of the tensors $X=e_1$ and $Z=e_3$. Unless
otherwise specified, musical duals are taken with respect to $h$.
Our sign convention gives $R_g(U,V,U,V)=1$ for an orthonormal pair on the unit round sphere.

We call a tensor rational if it can be written in the ambient
coordinates with rational functions having no pole on $M$. In the
following construction the coefficients of these functions belong
to $\mathbb Q$.
Let $H_1,H_2$ be the tensors in
\eqref{eq:H12}, with $u=1$ and $v=1/4$. These formulas, given in
Section~\ref{sec:construction}, are fixed throughout the paper.
Define the global scalar
\begin{equation}\label{eq:intro-source}
 S=[t^3]\,R_{h+tH_1+t^2H_2}
 \left(K_Z,-J_Z+\tfrac t8K_X,K_Z,-J_Z+\tfrac t8K_X\right).
\end{equation}
Here $[t^3]$ means the coefficient of $t^3$ at zero. In particular,
$S$ depends only on the already specified first two tensors.

Our first result is the following. The expression for
$H_3^{\mathrm{ex}}$ in \eqref{eq:exact-H3} involves seven simultaneous
rotations about $Z$ whose matrices have rational entries.
\begin{theorem}\label{thm:exact-main}
For the tensors just specified, the family
\[
 g_s=h+sH_1+s^2H_2+s^3H_3^{\mathrm{ex}}
\]
consists of smooth Riemannian metrics with positive sectional
curvature for all sufficiently small $s>0$. The three deformation
tensors are globally rational and have rational coefficients.
Moreover,
\[
                 \lim_{s\downarrow0}\frac{\min K_{g_s}}{s^3}
                         =\frac1{192}.
\]
\end{theorem}

In fact the third coefficient of the reduced curvature numerator
on $\Sigma$ is $1/576$. The squared area of the bivector used in
\eqref{eq:intro-source} is $1/3$ there. This accounts for the
constant in the theorem.

To understand why a nonscalar tensor is useful, consider the
equatorial torus
$\Sigma=(S^2\cap Z^\perp)\times(S^2\cap Z^\perp)$. If $\alpha,\beta$
are its circle angles, set
$\phi=(\alpha+\beta)/2$ and $\theta=(\beta-\alpha)/2$. On the
covering torus the background metric is
$d\phi^2/3+d\theta^2$, so its Laplacian is
$\Delta_\Sigma=3\partial_\phi^2+\partial_\theta^2$. The following
result concerns the precise scalar equation for the fixed source
\eqref{eq:intro-source}.

\begin{theorem}\label{prop:no-rational-poisson}
The equation
\[
                  \Delta_\Sigma\chi=S|_\Sigma-\frac1{576}
\]
has no smooth solution whose pullback to the covering torus is
rational in $e^{i\phi},e^{i\theta}$. In particular, no ambient
rational function with denominator nonzero on $\Sigma$ solves this
equation.
\end{theorem}

This assertion concerns exact equality for the specified source.
Its right hand side has mean zero by \eqref{eq:two-source-modes},
so the equation has a smooth solution. A rational approximation
to such a solution may still suffice for strict positivity. To obtain a rational tensor we
observe that the variation of the curvature numerator corresponding
to $f(J_Z^\flat)^2$ is $-\tfrac12\partial_\phi^2 f$ on $\Sigma$.
Only three pairs of nonconstant frequencies occur in $S$ under
simultaneous rotations. We invert this last operator on these
frequencies and treat the mean by a polynomial conformal change.

We now turn to the question of homothety. In the second tensor
we may replace the cubic polynomial $f_1$ by the polynomial
$f_\zeta=(1-\zeta)f_0+\zeta f_1$ of \eqref{eq:profile-interval}.
The resulting metrics will be denoted by $g_{s,\zeta}$. Thus
$g_s=g_{s,1}$. We may go further.
We shall vary the second tensor while keeping both $H_1$ and,
for fixed $\zeta$, the third tensor unchanged.

Give the space of smooth metrics its
$C^\infty$ topology. Put
{\small\[
 \M=\operatorname{Met}(M)/(\dif(M)\times\R_{>0}),\quad
 \M_+=\{[g]:\sec_g>0\},\quad
 \M_*=\{[g]\in\M_+:\iso(g)=1\}.
\]}
Constant scaling is removed by normalizing to a common volume.
The quotient is Hausdorff by the properness of the diffeomorphism action
on metrics of a closed manifold \cite{Ebin,CK}.

Denote by $Q=[-1,1]^{\mathbb N}$ the Hilbert cube with the product
topology. For $\lambda=(\lambda_j)\in Q$ put
$(\iota\lambda)_j=(-1)^{j+1}\lambda_j$. Define
\[
 F(p,r)=(Rp,-Rr),\qquad R=\operatorname{diag}(1,-1,1).
\]
For each fixed rational $\kappa\in(0,1]$ we have the following result.
\begin{theorem}\label{main}
There is a number $s_0>0$ such that the metrics $g(s,\zeta,\lambda)$
defined in \eqref{family} are real analytic and have positive
sectional curvature for $0<s\le s_0$, $0\le\zeta\le1$ and
$\lambda\in Q$. Moreover,
\[
 \lim_{s\downarrow0}s^{-3}\min K_{g(s,\zeta,\lambda)}
 =\frac1{192}
\]
uniformly in $\zeta$ and $\lambda$. If
$g(s,\zeta,\lambda)=a\varphi^*g(t,\xi,\mu)$ in this range, then
$a=1$, $s=t$, $\zeta=\xi$, and
\[
 (\varphi,\mu)=(\mathrm{id},\lambda)
 \quad\text{or}\quad(\varphi,\mu)=(F,\iota\lambda).
\]
Conversely, both possibilities give equality. In particular the full
group of isometries is $\{1,F\}$ if $\lambda_{2j}=0$ for all $j$,
and is trivial otherwise. The family induces a topological embedding
of the compact cone
\[
 \frac{[0,s_0]\times[0,1]\times(Q/\langle\iota\rangle)}
 {\{0\}\times[0,1]\times(Q/\langle\iota\rangle)}
 \longrightarrow\overline{\M_+}
\]
with vertex $[h]$.
\end{theorem}

Taking $\lambda=0$ we see that any two different points of
$(0,s_0]\times[0,1]$ give nonhomothetic metrics $g_{s,\zeta}$.
The same $s_0$ works however close the two points may be. The
involution $F$ reverses the orientation of $M$. Consequently we
obtain the following application.
\begin{corollary}\label{orientation}
For every metric $g_{s,\zeta}$ with $0<s\le s_0$, every neighborhood of its
class contains embedded copies of $\RP^k$ in $\M_*$ for every $k\ge1$.
The double cover that remembers the orientation pulls back to the
antipodal cover on each copy. Consequently its characteristic class
$w\in H^1(\M_*;\mathbb F_2)$ satisfies $w^k\ne0$ for every $k\ge1$,
even on the intersection of $\M_*$ with any such neighborhood.
The same holds in every neighborhood of the vertex.
\end{corollary}

We emphasize that the cohomology in this corollary is taken on
$\M_*$. Each of our projective spaces contracts when the central
metric $g_{s,\zeta}$ is admitted. Theorem~\ref{main} describes a
subspace of the quotient and leaves open the structure of a full
neighborhood of $[h]$.

Finally we compare our metrics with those of the authors mentioned
above. The parameters on the two sides are independent.
\begin{theorem}\label{sep}
For sufficiently small $s>0$ the metrics in Theorem~\ref{main}
are not homothetic to any member of a fixed positive Brendle--Hung
branch or of a fixed positive Burago--Qiu sequence converging, up
to scale, to the round product. The same conclusion holds locally
for the Fang--Wu family with fixed coefficient, for both Li--Petersen
families and for the Cavenaghi--Georgiev--Speran\c ca families
under the hypotheses of Section~\ref{comparisons}.
\end{theorem}

The threshold may depend on the branch or sequence. For the last
construction we give a uniform assertion for large $N$ with the
specified extensions and bounds on the couplings. We also compare
the first tensors of Burago and Qiu at the Cheeger parameter one
separately from the assertion concerning their sequence.

Our construction uses the normal reduction and the even coupling
directions of Brendle and Hung \cite{BH}. We derive the curvature
formula for a redundant frame, used also in our work with Zhang
\cite{DHZ11}, in Appendix~\ref{sec:frame}. Sections~\ref{sec:preliminaries}--\ref{sec:correction}
give the rational deformation. In Section~\ref{profiles} we specify
the further changes of the second tensor. To distinguish the
resulting metrics we first determine the stabilizer of the first
variation modulo Lie derivatives. An integral of the reduced
second variation distinguishes two fixed polynomial profiles.
For a common interval we need an estimate which is valid even
when the difference of the profiles is concentrated at arbitrarily
high frequencies. This estimate and the proof of Theorem~\ref{main}
are given in Section~\ref{uniform}.

\section{Preliminaries}
\label{sec:preliminaries}
\label{sec:criterion}
In this section we recall the reduction which will be used to
pass from curvature coefficients to global positivity. Minimizing
over normal directions to the complete zero set allows both the
point and its two-plane to move. It also avoids choosing a
plane chart which degenerates on a diagonal. The following is a
normal-bundle presentation of the reduction used in Brendle--Hung \cite[Section 2]{BH}. In particular the second and
third reduced-coefficient formulas below reproduce their Lemma 2.1.
We include proofs to specify the normalization and to explain
why the minimization is uniform on the complete zero set.

Let $Y$ be a compact smooth manifold and $f(s,y)$ smooth for $|s|<s_*$.
Suppose $f_0=f(0,\cdot)\ge0$, its zero set $Z$ is a closed embedded
submanifold, and
\[
 \ker\operatorname{Hess}_Z f_0=TZ,
 \qquad \operatorname{Hess}_Z f_0\big|_{\nu Z}>0.
\]
In the curvature problem this Morse--Bott condition means that the background curvature has
strict quadratic growth normal to its zero set, and its Hessian
vanishes exactly in directions tangent to that set.

Choose a smooth tubular chart $\Phi(z,w)$ on a disc bundle in $\nu Z$,
with $\Phi(z,0)=z$, and expand
$f(s,\Phi(z,w))=f_0(z,w)+sf_1(z,w)+s^2f_2(z,w)+s^3f_3(z,w)+O(s^4)$.
Assume $f_1(z,0)=0$. The least value need not remain at $w=0$. In fact its
first displacement is $sw_1$. The matrix $H$ measures the
background quadratic growth, and $r$ measures the first-order
change pushing the minimum away from the zero section.
Substitution of this displacement gives the effective second
and third coefficients $A_2,A_3$ below. All derivatives are at
$w=0$. Define
\begin{align}
 H&=D_w^2f_0,\quad r=D_wf_1,\quad w_1=-H^{-1}r,\label{eq:reduction-first}\\
 A_2&=f_2-\tfrac12r^TH^{-1}r,\label{eq:reduction-second}\\
 A_3&=f_3+D_wf_2[w_1]+\tfrac12D_w^2f_1[w_1,w_1]
              +\tfrac16D_w^3f_0[w_1,w_1,w_1].\label{eq:reduction-third}
\end{align}

\begin{theorem}[Positive reduced coefficients imply global positivity]
\label{thm:compact-criterion}
Under these hypotheses, suppose $A_2\ge0$ on $Z$ and
$A_3>0$ on $C=\{z\in Z:A_2(z)=0\}$. Then there are $c>0$ and
$\varepsilon>0$ such that $f(s,y)\ge cs^3$ for every $y\in Y$ and
$0<s\le\varepsilon$.
\end{theorem}
\begin{proof}
Compactness gives a uniform disc radius and parameter interval on which
$D_w^2 f\ge\lambda I$ for some $\lambda>0$. The implicit function
theorem, or strong convexity and the outward radial derivative on the
disc boundary, gives a unique interior fiber minimum $w(s,z)=O(s)$.
It is smooth and has expansion $sw_1+s^2w_2+O(s^3)$ uniformly in $z$.
Substitution and $Hw_1+r=0$ cancel all terms involving $w_2$ through
order three. The normal minimum therefore satisfies
\[
 U(s,z)=s^2A_2(z)+s^3A_3(z)+O(s^4)
\]
with a uniform remainder. Every point in this disc bundle has value
at least $U(s,z)$, so this is a bound for moving points, not just fixed
points of $Z$.

If $C$ is nonempty, choose an open neighborhood $V\subset Z$ of $C$
and $b>0$ with $A_3\ge b$ on $V$. On $V$, nonnegativity of $A_2$
gives $U\ge(b/2)s^3$ for small $s>0$. On $Z\setminus V$, if nonempty,
$A_2$ has a positive minimum, which dominates the bounded cubic term
and the fourth-order remainder. If $C$ is empty, the same second-order
argument applies on all of $Z$. Finally, the complement of a smaller
open disc image in $Y$ has a positive minimum for $f_0$. Uniform
continuity preserves half that gap for small $s$, and a further decrease
of $\varepsilon$ makes it at least $cs^3$. These estimates cover $Y$.
\end{proof}

We now apply this theorem to the Grassmann bundle of a compact Riemannian manifold.

\begin{corollary}[Application to all sectional curvatures]
\label{cor:curvature-criterion}
Let $h$ be a smooth nonnegatively curved metric on a closed manifold
and $g_s$ a smooth metric family with $g_0=h$. On
$Y=\operatorname{Gr}_2(TM)$ use
\[
 f(s,x,\pi)=\frac{R_{g_s}(A,B,A,B)}{|A\wedge B|_h^2},
 \qquad\pi=\operatorname{span}\{A,B\}.
\]
If the preceding hypotheses hold, then $g_s$ has positive sectional
curvature for all sufficiently small positive $s$. If in addition
$g_s\le\Lambda h$, a lower bound $f\ge cs^3$ gives
$K_{g_s}\ge cs^3/\Lambda^2$.
\end{corollary}
\begin{proof}
The fixed-$h$ denominator makes $f$ a smooth scalar on the compact
Grassmann bundle. The theorem applies. The squared area ratio is at
most $\Lambda^2$ by the two eigenvalues of $g_s$ on each plane.
\end{proof}

The following proposition allows us to use different transverse coordinates in the calculation. See also \cite[Lemmas 2.7--2.8]{BH}.

\begin{proposition}[Change of transverse coordinates]
\label{prop:transverse}
Suppose another smooth transverse chart has the same zero-section
identification and the same scalar normalization. Then its coefficients
satisfy $A'_2=A_2$ and
$A'_3=A_3+d_ZA_2(W)$ for some smooth tangent field $W$ on $Z$.
In particular $A_3|_C$ is independent of the transverse chart when
$A_2\ge0$. If one also changes the scalar normalization to $\omega f$,
with $\omega>0$, its second coefficient is $\omega_0A_2$ and its third
coefficient on $C$ is $\omega_0A_3$.
\end{proposition}
\begin{proof}
Express the new minimum curve in the old coordinates. Its base is
$z+sW+O(s^2)$ and its normal coordinate differs from the old minimizer
at that base by $O(s^2)$. Indeed along the curve $f_z=O(s^2)$, and
transversality plus new normal stationarity gives $f_w=O(s^2)$.
The invertible old normal Hessian then gives that displacement bound.
The difference in function values from old normal minimization is
$O(s^4)$. Expanding $U(s,z+sW+O(s^2))$ proves the first formula.
At a zero of a nonnegative smooth function, $d_ZA_2=0$.
For $\omega f$, the extra derivative and tilt terms at order three
are multiples of $A_2$ or $d_ZA_2$, hence vanish on $C$. The surviving
factor is $\omega_0$. This is also the special case of the transformation
law in \cite[Lemmas 2.7--2.8]{BH}.
\end{proof}

Fixed-base plane graphs may fail to be transverse to $Z$. Their inverse
Hessian is not used at such points. An identity computed on a dense
regular subset extends across them only after both sides have been
identified as smooth functions on the global normal bundle or on $C$.

\section{The scalar equation on the flat torus}
\label{sec:scalar-obstruction}

In this section we explain the distinction between smooth and
rational correction. The smooth conformal method of \cite{BH}
reduces the final step to a Poisson equation on the critical torus.
If rationality is required, a smooth solution of this equation need
not be rational. We shall see this directly from one Fourier
coefficient. This observation also suggests which part of the
curvature operator should be changed.

The source $S$ in \eqref{eq:intro-source} is fixed by the complete
tensors of Section~\ref{sec:construction}. With the angles used in
the introduction, its zero and second $\phi$ coefficients are
\begin{equation}\label{eq:two-source-modes}
 \begin{split}
 S_0(\theta)&=\frac1{576}+\frac{25}{2}\sin(2\theta),\\
 S_2(\theta)&=\frac{25i}{4}
                 -\frac{\cos(2\theta)}{384(4-\cos^2(2\theta))}.
 \end{split}
\end{equation}
Only the second identity is needed for the obstruction. Both
identities are obtained from the values and first two spatial
derivatives of the metric, its spatial two-jets, by the rational calculation described in
Section~\ref{sec:verification}. They are not inferred from a fitted
source or from the final correction.

\begin{proof}[Proof of Theorem~\ref{prop:no-rational-poisson}]
Put $z=e^{i\phi}$ and $y=e^{i\theta}$ on the covering torus. The
source has $\phi$ frequencies only between $-3$ and $3$. The global
weight argument proving this fact is given in
Lemma~\ref{lem:finite-support}. If a smooth periodic solution
$\chi$ existed, then for every $|m|>3$ its coefficient would satisfy
$\chi_m''-3m^2\chi_m=0$. Periodicity gives $\chi_m=0$. Thus any
smooth solution has finite $\phi$ support, regardless of how it is
represented.

Suppose in addition that $\chi$ is rational in $z,y$. Its finite
Laurent expansion in $z$ has coefficients rational in $y$. One way
to see this is to evaluate at seven distinct constant circle points
and invert the Laurent--Vandermonde matrix. For seventh roots of
unity, with $\omega=e^{2\pi i/7}$, this reads
\[
 \chi_m(y)=\frac17\sum_{j=0}^6\omega^{-jm}\chi(\omega^j,y),
                  \qquad -3\le m\le3.
\]
The identity on the real torus continues as a rational identity.
After cancellation of common factors the evaluations are defined
as rational functions. Smoothness excludes an uncancelled pole
along a whole real circle.

In particular, $f(y)=\chi_2(y)$ would be rational and, by
\eqref{eq:two-source-modes}, would satisfy
\[
 \frac{d^2f}{d\theta^2}-12f
    =\frac{25i}{4}
       -\frac{\cos(2\theta)}{384(4-\cos^2(2\theta))}.
\]
The right side has a genuine simple pole at a complex point
$\theta_0$ with $\cos(2\theta_0)=2$ or $-2$.
Here $\sin(2\theta_0)\ne0$ and $y_0=e^{i\theta_0}$ is finite and
nonzero, so $\theta$ is a valid local complex coordinate for $y$.
If the rational function $f$ has a pole of order $k\ge1$ there,
then $f''$ has a nonzero pole of order $k+2$. This highest pole
cannot cancel with $-12f$ to leave a simple pole. If $f$ has no pole,
the left side is holomorphic. Both alternatives are impossible.

Finally, an ambient rational function without a pole on $\Sigma$
restricts to a rational function of $z,y$, because
$e^{i\alpha}=z/y$ and $e^{i\beta}=zy$. The last assertion of the
theorem follows.
\end{proof}

The proof identifies a limitation of the scalar operator, not a
failure of the positivity method. The second derivative in $\theta$
is responsible for the mismatch of complex pole orders. We now
explain how a tensor correction removes that derivative from the
equation to be solved.

The torus $\Sigma$ is totally geodesic for $h$, as follows either
from its reflection symmetry or from the Cheeger construction.
Consequently the extrinsic term in the Gauss equation has zero
first variation. The linear response of the ambient tangent-plane
curvature is therefore the response of its flat induced metric.
This gives the following elementary formula, which is the reason
for choosing the particular rank-one tensor below.

\begin{lemma}\label{lem:tensor-response}
For smooth global scalars $f,\chi$, let $L$ denote the first
variation of the curvature numerator on the tangent plane of
$\Sigma$, evaluated on $(K_Z,-J_Z)$. Then
\[
 L\bigl(f(J_Z^\flat)^2\bigr)=-\tfrac12\partial_\phi^2 f,
 \qquad
 L(6\chi h)=-\Delta_\Sigma\chi.
\]
\end{lemma}
\begin{proof}
For a tangential symmetric tensor $\tau$ on the flat metric
$h|_\Sigma=d\phi^2/3+d\theta^2$, the covariant linear curvature
formula is
\[
 L\tau=\partial_\phi\partial_\theta\tau_{\phi\theta}
       -\tfrac12\partial_\theta^2\tau_{\phi\phi}
       -\tfrac12\partial_\phi^2\tau_{\theta\theta}.
\]
Now $J_Z=-\partial_\theta$, so
$J_Z^\flat|_{T\Sigma}=-d\theta$. The tensor $f(J_Z^\flat)^2$
has only the entry $\tau_{\theta\theta}=f$. For $6\chi h$ the
diagonal entries are $2\chi,6\chi$. Substitution gives both
identities. The total geodesy noted above justifies using this
intrinsic calculation for the ambient first variation.
\end{proof}

The first operator in the lemma has constants as its kernel in the
$\phi$ variable, but it acts on every nonzero frequency by a nonzero
number. When the source has finite frequency support, its inverse
can therefore be realized using finitely many rotations. The
zero-frequency part still requires a separate geometric correction.
Keeping these two tasks distinct leads to the following general
principle.
\section{A finite rational correction principle}
\label{sec:finite-principle}

We first isolate the finite-dimensional fact used in the
construction. It is simply interpolation on circle characters.
The geometric content will enter through the linear curvature
response and the extension of the tensors. Stating the algebraic
step separately makes clear which hypotheses require geometry.

Let $\mathrm R_\gamma$ be a circle action and write
$\mathrm U_\gamma f=f\circ\mathrm R_\gamma$. A function has circle
support $|m|\le d$ if it is a sum of characters with those
frequencies under this action. This definition concerns the global
action. It does not depend on a choice of angular coordinate near
a special orbit. Let $\mathrm D$ be its infinitesimal generator,
and let $\mathrm P_0$ denote circle averaging.

For a finite-support function, any specified real multiplier with
the appropriate conjugation symmetry can be recovered from a
finite list of orbit values. The next lemma records the multiplier
needed for curvature.

\begin{lemma}\label{lem:general-stencil}
Fix $a>0$ and an integer $d\ge1$. On circle support $|m|\le d$ there is a
real finite rotation operator $\mathrm T_d$ with symbols
\[
 t_0=0,\qquad t_m=-\frac1{am^2}\quad(0<|m|\le d).
\]
It satisfies
\[
              -a\mathrm D^2\mathrm T_d=-(I-\mathrm P_0).
\]
If $a$ is rational and the action admits rational rotation matrices,
the operator may be chosen with rational matrices and rational
weights.
\end{lemma}
\begin{proof}
Choose $2d+1$ distinct circle numbers $z_j$. The matrix
$(z_j^m)_{-d\le m\le d,\,1\le j\le2d+1}$ is invertible, since
multiplying its columns by $z_j^d$ gives a Vandermonde matrix.
Solve $\sum_jw_jz_j^m=t_m$ for the weights. The equations at $m$
and $-m$ are conjugate and have equal real right sides, so uniqueness
gives real weights. If the real and imaginary parts of every $z_j$
are rational, the corresponding real system has rational entries
and a rational solution. There are arbitrarily many distinct
rational circle points, obtained from
$((1-t^2)/(1+t^2),2t/(1+t^2))$ with rational $t$.
The operator identity follows by multiplying each symbol by
$am^2$.
\end{proof}

To apply this observation to curvature, a source function on the
critical torus must be the restriction of a smooth global
finite-support function. We also need a globally defined tensor
whose linear response is the circle second derivative, and a
separate tensor to correct the invariant part. These are genuine
hypotheses. In particular, interpolation alone cannot provide a
global tensor extension or a positive mean.

\begin{theorem}[Finite tensor correction]\label{prop:finite-orbit-criterion}
Let $h$ be a nonnegatively curved metric on a closed manifold.
Suppose the zero set of its fixed-$h$-area curvature is a compact
embedded submanifold of the Grassmann bundle, with positive
normal Hessian as in Theorem~\ref{thm:compact-criterion}.
For the family $g_s^0=h+sH_1+s^2H_2$, suppose that the first
coefficient vanishes on this zero set and the effective second coefficient
is nonnegative and its zero set is the tangent lift of a totally
geodesic flat torus $\Sigma$.

Choose a global parallel tangent frame on $\Sigma$ and measure the
following numerators and responses in that frame. Assume that the
reduced third curvature numerator on this lift is
the restriction of a smooth global scalar $S$ with circle support
$|m|\le d$. The circle action is assumed to preserve $\Sigma$.
Suppose there are global symmetric tensors $\eta,\tau_0$ and
constants $a,\mu>0$ such that, on its tangent plane,
\[
 L(f\eta)=-a\mathrm D^2(f|_\Sigma),\qquad
 L\tau_0=\mu-\mathrm P_0(S|_\Sigma)
\]
for every smooth global $f$. Then
\[
       g_s=g_s^0+s^3\{\tau_0+(\mathrm T_dS)\eta\}
\]
has positive sectional curvature for all sufficiently small $s>0$.
If all the data, the constant $a$ and the action in
Lemma~\ref{lem:general-stencil} are rational, the third tensor is
rational.
\end{theorem}
\begin{proof}
Adding a third-order tensor changes neither the first plane tilt
nor the effective second coefficient. On the critical lift its
contribution to the third numerator is its linear curvature
response at the background tangent plane. The new numerator is
therefore
\[
 S-(I-\mathrm P_0)S+\mu-\mathrm P_0S=\mu.
\]
Division by the positive background area preserves strict
positivity. The compact normal-bundle criterion now applies on the
whole Grassmann bundle. Global smoothness follows from the assumed
global tensors and the finite group operations. Rationality follows
from the same operations and Lemma~\ref{lem:general-stencil}.
\end{proof}

For $S^2\times S^2$, Lemma~\ref{lem:tensor-response} supplies
$\eta=(J_Z^\flat)^2$ and $a=1/2$. The source identities
\eqref{eq:two-source-modes} show that the invariant part can be
corrected by $\tau_0=6\chi_0h$, where
$\chi_0=-25(p_xr_y-p_yr_x)/8$. Thus the geometric hypotheses of
the theorem have explicit realizations in the present example.
The next section constructs the lower-order tensors which make
this correction sufficient for global positivity.
\section{The background and the first two deformation tensors}
\label{sec:construction}
We shall now construct the tensors occurring in Theorem~\ref{thm:exact-main}.

Let $M=S^2\times S^2$, with points $(p,r)$ and unit round product metric $q$.
Write
\[
 h=\tfrac12g_{\CM,1},\quad c=p\cdot r,\quad D=4-c^2,\quad
 a=X=e_1,\quad b=e_2,\quad Z=e_3.
\]
All preferred vectors on the right are fixed Cartesian vectors.
For $w\in\mathbb R^3$ define
\[
 K_w=(w\times p,w\times r),\qquad
 J_w=(w\times p,-w\times r).
\]
The musical symbol $\flat$ below always denotes the $h$-dual.
For symmetric tensors and symmetric matrix products use
$u\odot v=(u\otimes v+v\otimes u)/2$ and
$\sym(uv^T)=(uv^T+vu^T)/2$.

There are six round-dual one-forms
\[
 \beta_i=(e_i\times p)\cdot dp,\qquad
 \gamma_i=(e_i\times r)\cdot dr,
 \qquad \vartheta=(\beta_1,\beta_2,\beta_3,\gamma_1,\gamma_2,\gamma_3)^T.
\]
For a symmetric six by six matrix function $F$ set
$\mathcal T(F)=\vartheta^TF\vartheta$.
In particular, an off-diagonal three by three block contributes twice to
the corresponding mixed covariant tensor. The forms are redundant but
globally smooth and Parseval for $q$.

\paragraph{Two restrictions on a direct coefficient search.}
If $F(-p,-r)=F(p,r)$, the metric $h+\mathcal T(F)$ cannot have positive
sectional curvature. Indeed simultaneous antipodal pullback fixes $h$
and each of the six one-forms. It is a free, orientation-preserving
involution. Its quotient would be a compact orientable positively curved
four-manifold with fundamental group $\mathbb Z/2$, contrary to Synge's
theorem \cite{Synge}. This excludes every constant $F$, and every wholly
even coefficient ansatz, at all amplitudes for which it defines a metric.

There is also a necessary differential condition for a smooth positive
path $g_s=h+sk+O(s^2)$ for all sufficiently small $s>0$.
On every background flat torus $T_n$, its first curvature coefficient
must vanish identically. The torus is initially totally geodesic, so
ambient and intrinsic first curvature variations agree by the Gauss
equation. Gauss--Bonnet makes their integral zero. Positivity for small
$s>0$ makes the coefficient nonnegative. In flat circle coordinates this
necessary condition is
\[
 \partial_\alpha\partial_\beta k_{\alpha\beta}
 -\tfrac12\partial_\alpha^2 k_{\beta\beta}
 -\tfrac12\partial_\beta^2 k_{\alpha\alpha}=0.
\]
Thus independently favorable pointwise second derivatives need not arise
from globally compatible functions. The construction below satisfies
this differential condition before opening the zero planes at higher
orders.

\subsection{The first tensor and its quadratic repairs}
The antipodal restriction above explains the need for an odd
part in the deformation. We choose the following tensor because
its coefficients are globally affine and its first curvature
variation vanishes on every background flat torus. Set $k=\mathcal T(F^{(1)})$, with
\begin{equation}\label{eq:F1}
 \begin{split}
 F^{(1)}_{11}&=3(a\cdot p)I-3\sym(br^T),\\
 F^{(1)}_{22}&=3(b\cdot r)I-3\sym(ap^T),\\
 F^{(1)}_{12}&=(a\cdot p+b\cdot r)I+ap^T+rb^T,
 \qquad F^{(1)}_{21}=(F^{(1)}_{12})^T.
 \end{split}
\end{equation}
This tensor is odd under the simultaneous antipodal map. It is specified
by globally affine coefficient functions. No spatial jets are selected
independently.

\subsection{Determining a global coefficient function from curvature}
\label{sec:inverse-design}

We explain how the profile in \eqref{eq:F2} is determined. The
background and the first tensor have already been fixed. In the
second mixed block we instead leave a constant $\mu$ and a smooth
function $f$ undetermined by putting
\[
 F^{(2)}_{12}=\mu(a\cdot p)(b\cdot r)I+f(c)\sym(ab^T).
\]
The derivatives of this expression are always taken from the same
global function. They are not independent pointwise parameters.
Write $a_n=a\cdot n$, $b_n=b\cdot n$,
$a_t=a\cdot(n\times p)$, and $b_t=b\cdot(n\times r)$.
The contracted curvature formula, including minimization over the
first plane displacement, gives
\begin{align*}
 Q_2={}&P(c)(a_n^2+b_n^2)+(\mu-37/2)a_tb_t\\
 &+\{E_*(c)+cf'(c)-(1-c^2)f''(c)\}a_nb_n,\\
 E_*(c)&=-\frac{c(516c^4+15647c^2+1552)}{72(16-c^2)}.
\end{align*}
Here $Q_2$ is in the $(U,V)$ numerator normalization, and $P$ is
given in Lemma~\ref{lem:second}. The six-axis polarization in
\path{verification/derive_profile.py}
derives this identity from the metric and its first two derivatives.

If $a_n=b_n=0$, the product $a_tb_t$ takes both signs. Nonnegativity
for all such zero planes requires $\mu=37/2$ in this ansatz. The
remaining freedom is a differential one. On the flat torus
$c=\cos(\beta-\alpha)$, and the mixed block contributes
$f(c)a_nb_n$ to the mixed metric entry. Thus
\[
 \partial_\alpha\partial_\beta f(c)
                   =cf'(c)-(1-c^2)f''(c).
\]
This is the part of the redundant formula that determines the
coefficient function.

Choose the smallest odd polynomial with two independent coefficients,
$f(c)=Ac+Bc^3$. Its response is $(A-6B)c+9Bc^3$.
We cancel the slope of the remaining mixed term at $c=0$ and its
value at $c=1$. These are useful design choices, not necessary
conditions on every possible repair. They give
\[
 A-6B=\frac{97}{72},\qquad A+3B=\frac{1181}{72}.
\]
Consequently
\[
 f(c)=\frac{2459}{216}c+\frac{271}{162}c^3,
 \qquad E_*(c)+cf'(c)-(1-c^2)f''(c)
             =\frac{200c^3(1-c^2)}{9(16-c^2)}.
\]
This supplies the global polynomial in \eqref{eq:F2}. The function,
its derivatives and its parameter interval are subsequently checked
by the same curvature formula.

The first-order vanishing condition is only the first step.
The effective quadratic term contains a mixed contribution from
the two odd axes. The following polynomial tensor cancels that
contribution and leaves the positive form computed in
Lemma~\ref{lem:second}. Let $\ell=\mathcal T(F^{(2)})$, where both diagonal blocks vanish and
\begin{equation}\label{eq:F2}
 F^{(2)}_{12}=\frac{37}{2}(a\cdot p)(b\cdot r)I
       +\left(\frac{2459}{216}c+\frac{271}{162}c^3\right)\sym(ab^T).
\end{equation}
The lower-left block is the transpose. These coefficients are global polynomials with rational coefficients.
Their ambient degree is at most six.

The even coupling directions are taken from the Brendle--Hung
construction. They provide the third-order opening after the
second coefficient has been controlled. Their mixed terms with
the new odd tensor require separate repairs. Use
\[
 C=(K_Z^\flat)^2,\qquad D_1=K_X^\flat\odot J_Z^\flat.
\]
Here $D_1$ is a tensor and must not be confused with the scalar $D=4-c^2$.
Write $Z_p=Z\cdot p$, $Z_r=Z\cdot r$, $X_p=X\cdot p$, $X_r=X\cdot r$.
To cancel those mixed second coefficients, define $W_c=\mathcal T(F^c)$ and $W_d=\mathcal T(F^d)$ by zero mixed blocks and
\begin{equation}\label{eq:Wc}
 F^c_{22}=(Z_p/3-cZ_r/2)\sym(aZ^T),\qquad
 F^c_{11}=(Z_r/3-cZ_p/2)\sym(bZ^T),
\end{equation}
\begin{equation}\label{eq:Wd}
 \begin{split}
 F^d_{22}&=(3Z_p/2-cZ_r/4)\sym(aX^T)
                     -(cX_r/4)\sym(aZ^T),\\
 F^d_{11}&=(-3Z_r/2+cZ_p/4)\sym(bX^T)
                     +(cX_p/4)\sym(bZ^T).
 \end{split}
\end{equation}
All functions in these two repairs have degree at most three.

The quadratic responses of the even directions must also be
included. The pure $C$ response has the quotient interpretation
in Appendix~\ref{sec:geometric-CC}. The mixed response permits
the rational replacement below. The remaining tensors are
\begin{equation}\label{eq:even2}
 \begin{split}
 C_2={}&h(K_Z,K_Z)(K_Z^\flat)^2,\\
 D_2={}&\tfrac1{12}h(J_X,J_X)(J_Z^\flat)^2,\\
 E_2={}&-\frac{(Z_rX_r-Z_pX_p)(4+c^2)}{12(4-c^2)^2}(J_Z^\flat)^2\\
       &+\frac{Z_r^2-Z_p^2}{2(4-c^2)}K_X^\flat\odot K_Z^\flat.
 \end{split}
\end{equation}
The last tensor is a rational replacement of the arctangent-containing
coupling tensor of Brendle and Hung \cite{BH}. Its relevant second variation is unchanged. The
change in the relevant third variation has zero circle average.

For real $u,v$ define the completely specified tensors
\begin{equation}\label{eq:H12}
 H_1=k+uC+vD_1,\qquad
 H_2=\ell+uW_c+vW_d+u^2C_2+v^2D_2+2uvE_2.
\end{equation}
We will take $u=1,v=1/4$. Every term in \eqref{eq:H12} is a global smooth
rational tensor. The scalar denominator $4-c^2$ is at least three.

\subsection{Curvature convention and the zero planes}
The tensor formulas determine their spatial derivatives as well
as their values. To compute curvature globally we use the six
rotation fields on the sphere factors. The resulting redundancy
is handled by the tangent quotient in Appendix~\ref{sec:frame}.
These fields are Killing for the auxiliary round product. They
are not assumed to be Killing for the deformed metric.

Use the signs
\[
 R(X,Y)Z=\nabla_{[X,Y]}Z-\nabla_X\nabla_YZ+\nabla_Y\nabla_XZ,
 \quad \calR_g(X,Y)=g(R(X,Y)X,Y).
\]
Round sectional curvature is then positive. With six rotation fields
$S(e_i)=(e_i\times p,0)$ and $S(e_{i+3})=(0,e_i\times r)$,
\[
 \Pi=S^{*q}S=\operatorname{diag}(I-pp^T,I-rr^T),\quad N=I-\Pi.
\]
The Gram matrix $G_{ij}=g(S(e_i),S(e_j))$ satisfies $G=\Pi G\Pi$,
and for a positive metric its exact inverse on the tangent quotient is
\[
 G^\dagger=(G+N)^{-1}-N.
\]
Koszul with this inverse gives the same curvature as an ordinary coordinate
calculation. In particular, its changing kernel must also be differentiated.
The programs use true spatial values, first derivatives and second derivatives
of the global tensors. There are no separately fitted formal jet fields.

\paragraph{Flat tori and normalization.}
For a unit normal $n$, let $T_n=(S^2\cap n^\perp)^2$. These tori are totally
geodesic and flat for $h$. In circle coordinates $\alpha,\beta$,
\[
 h|_{T_n}=\tfrac13(d\alpha^2+d\beta^2-d\alpha\,d\beta).
\]
The q-unit tangent vectors are
$U=(n\times p,0)$, $V=(0,n\times r)$, with
$|U\wedge V|_h^2=1/12$. At a generic point $p\ne\pm r$ this is the unique
zero plane. The parallel frame of Brendle and Hung is
\[
 m_3=K_n=U+V,\qquad m_4=-J_n=-U+V,
 \quad m_3\wedge m_4=2U\wedge V.
\]
Thus the corresponding curvature numerators differ by a factor four.
All third-order constants below use the numerator on $(m_3,m_4)$.

\begin{lemma}[Background zero planes]\label{lem:zeros}
The complete background zero-plane description is
\begin{equation}\label{eq:zeros}
 (p,r,[n])\longmapsto
 \operatorname{span}\{(n\times p,0),(0,n\times r)\},
 \qquad n\cdot p=n\cdot r=0.
\end{equation}
Off $p=\pm r$ the zero plane is unique. At either diagonal the
zero-plane fiber is $\mathbb{RP}^1$.
\end{lemma}
\begin{proof}
Here is a short submersion proof, also consistent with
\cite[Section 3 and Appendix B]{BH}. Define the orbit map and its
adjoint by
\[
 V_x\omega=(\omega\times p,\omega\times r),\quad
 \mu_x(A)=p\times A_p+r\times A_r,\quad
 C_x=(I+V_xV_x^*)^{-1}.
\]
The horizontal lift of a vector $A$ for the Cheeger quotient of
$(M,q)\times SO(3)$ is $(C_xA,-\mu_x(C_xA))$ at the group identity.
The group has its standard bi-invariant metric. If a plane has zero
curvature downstairs, O'Neill's nonnegative curvature formula forces
both the round product curvature of $C_x\pi$ and the group bracket
term to vanish. Vanishing of the two factor area terms makes
$C_x\pi=\operatorname{span}\{(v,0),(0,w)\}$, with both vectors
nonzero. The group condition says that $p\times v$ and $r\times w$
are parallel. Hence there is a unit $n$ perpendicular to $p,r$ and
$C_x\pi=\operatorname{span}\{U,V\}$, where
$U=(n\times p,0)$ and $V=(0,n\times r)$.
Now $\mu_x(U)=\mu_x(V)=n$ and
$V_xn=U+V$, so $I+V_xV_x^*$ preserves that plane. Thus the original
plane $\pi$ is the plane in \eqref{eq:zeros}.

Conversely the common reflection in $n^\perp$ preserves the explicit
background coefficient and fixes
$T_n=(S^2\cap n^\perp)^2$ pointwise, so $T_n$ is totally geodesic.
In its unit circle coordinates the restriction of $h$ is
\[
 h|_{T_n}=\tfrac13(d\alpha^2+d\beta^2-d\alpha\,d\beta),
\]
because $Wn=n/3$ for $W=(3I-pp^T-rr^T)^{-1}$.
It is flat, proving sufficiency. The zero-plane fibers follow at once.
\end{proof}

Let us determine the Hessian in the normal directions to the set of zero planes.

\begin{lemma}[Uniform background normal Hessian]\label{lem:background}
The zero set $\mathcal Z$ of $K_h$ in the full Grassmann bundle is a smooth
compact four-manifold. With the $q$-Sasaki metric (base metric $q$ and
Frobenius metric on infinitesimal plane graphs), its normal Hessian has
four positive eigenvalues, uniformly bounded below by $36/8575$.
\end{lemma}
\begin{proof}
Classical Cheeger submersion curvature and its zero-plane criterion give
$K_h\ge0$ and
\[
 \mathcal Z=\{(p,r,[n]):p\cdot n=r\cdot n=0\},\quad
 \pi=\operatorname{span}\{(n\times p,0),(0,n\times r)\}.
\]
The incidence manifold on the right is a smooth compact torus bundle over
$\mathbb{RP}^2$. Its map into the Grassmann bundle is an embedding since the
base variables are retained, and with fixed base the line $[n]$ is
recovered from the two-plane. Its differential in the remaining line
variable is nonzero, including at $p=\pm r$.

At a generic point rotate to $p=e_1,r=(c,s,0),n=e_3$, $s^2=1-c^2$.
Let $H$ be the exact vertical plane-graph Hessian of
$\calR_h(U,V)$, with coordinate order
$(N_1\text{ in }U,N_2\text{ in }U,N_1\text{ in }V,N_2\text{ in }V)$.
Normal base latitude changes $(r_0,s_0)$ give the zero-plane graph
derivative
\[
 J=\begin{pmatrix}-c/s&1/s\\0&0\\0&0\\-1/s&c/s\end{pmatrix}.
\]
For example $\delta n=(-r_0,(cr_0-s_0)/s,0)$, and differentiating
$n\times p,n\times r$ gives precisely the first and fourth rows.
The q-covariant derivative has no further term for these latitude
variations. The other two base directions have zero graph derivative.

Since the nonnegative background curvature vanishes identically on
$\mathcal Z$, its Hessian annihilates $T\mathcal Z$. Thus its nontrivial
six-dimensional block is
$[-J,I]^T(12H)[-J,I]$. The factor 12 is the fixed background area factor.
Direct rational curvature calculation gives the sum and product of its
four nonzero eigenvalues in the form
\[
 T=\frac{180(3c^2+4)}{(4-c^2)^3},\qquad
 E=\frac{256(16-c^2)}{(4-c^2)^5}.
\]
The matrix $H$ is given in
\path{verification/global_audit/fresh_background_H.json}.
The trace and product are recorded in
\path{verification/global_audit/global_normal_certificate.json}.
An alternative derivation from the submersion formula is given in
Appendix~\ref{auditH}.
Nonnegative curvature makes the Hessian semidefinite. $E>0$ gives rank
four. At $c=\pm1$, smoothness of the full Hessian and the positive finite
limit of $E$ retain exactly four positive eigenvalues, even though the
vertical-only complement has degenerated. If $\lambda$ is their least,
AM--GM gives
\[
 \lambda\ge\frac{27E}{T^3}
 =\frac4{3375}\frac{(16-z)(4-z)^4}{(3z+4)^3}
 \ge\frac{36}{8575},\qquad z=c^2\in[0,1].
\]
The last inequality follows directly by using $16-z\ge15$, $4-z\ge3$,
and $3z+4\le7$. This positive uniform bound is sufficient for the compact
normal minimization used here.
\end{proof}

The numerical Hessian bound just stated uses the $q$-Sasaki metric.
For an $h$-Sasaki tubular chart one only needs a positive uniform
bound, which follows from compact equivalence of the two smooth
bundle metrics. The reduced second scalar is independent of this
choice of complement. This also explains why the $h$-Sasaki density
used in Section~\ref{sec:profile-separation} is compatible with
the present normal reduction.

\begin{lemma}[Effective second coefficient]\label{lem:second}
For the family $h+sk+s^2\ell$, the first numerator coefficient vanishes
on all background zero planes. At regular points, after minimizing over
nearby planes, the second coefficient in the $(U,V)$ normalization is
\begin{equation}\label{eq:PE}
 Q_2=P(c)(A^2+B^2)+E(c)AB,
 \quad A=a\cdot n,\quad B=b\cdot n,
\end{equation}
where
\[
 P(c)=\frac{36c^6+7261c^4-30876c^2+23744}{144(16-c^2)},\qquad
 E(c)=\frac{200c^3(1-c^2)}{9(16-c^2)}.
\]
This identity extends smoothly to the full compact background zero set in
the Grassmann bundle, and $Q_2\ge\frac{55}{768}(A^2+B^2)$.
\end{lemma}
\begin{proof}
The direct linear response on a flat torus is the commuting-field
case of Proposition~\ref{prop:contracted-redundant}. For
\eqref{eq:F1} it vanishes. The six-axis redundant calculation in
Section~\ref{sec:inverse-design}, including the first plane
displacement, gives the two self terms $P(c)A^2,P(c)B^2$ and
the unrepaired mixed coefficient $E_*(c)AB$. The first term in
\eqref{eq:F2} cancels the tangential mixed response. Its remaining
profile contributes $\{cf'-(1-c^2)f''\}AB$, giving the displayed
$E$. No saved plane Hessian or fitted source is used in this step.

For the bound put $z=c^2\in[0,1]$. Since $|c|^3\le c^2$,
\[
 2P-|E|\ge
 \frac{36z^3+8861z^2-32476z+23744}{72(16-z)}.
\]
The derivative of the numerator is
$108z^2+17722z-32476\le-14646<0$, so the numerator is at least
its value $165$ at one. Hence
$P-|E|/2\ge165/(2\cdot72\cdot16)=55/768$.
The estimate $|AB|\le(A^2+B^2)/2$ proves the assertion.

For the extension, Lemma \ref{lem:background} makes the zero set a compact
smooth four-dimensional submanifold of the full eight-dimensional
Grassmann bundle, with positive-definite normal Hessian of background
sectional curvature. The first coefficient vanishes on $\mathcal Z$, so
the effective second coefficient is a smooth scalar on its normal
quotient, independent of the chosen complement. At regular points the
vertical plane directions form such a complement, giving \eqref{eq:PE}.
The right side is a smooth function of $(p,r,[n])\in\mathcal Z$ and is
even in $n$. Density therefore extends the identity to both diagonals.
No inverse of the degenerate vertical plane Hessian is used there.
\end{proof}

\begin{lemma}[Coupling repairs]\label{lem:coupling}
The tensors $W_c,W_d$ cancel the entire effective second mixed terms
between $k$ and $C,D_1$, respectively. The even second blocks cancel the
$C^2$ and $CD_1$ terms. For $u=1,v=1/4$, the effective second coefficient
in the $(m_3,m_4)$ normalization satisfies
\[
 V^{(2)}\ge\frac{19}{72}\rho,
 \qquad\rho=1-(n\cdot Z)^2.
\]
Its zero set is precisely the lift of the equatorial torus
$\Sigma=(S^2\cap Z^\perp)^2$ with tangent plane $T\Sigma$.
\end{lemma}
\begin{proof}
The mixed effective bilinear coefficients in the circle normalization are
\[
 Q(k,C)=\tfrac{a_nZ_n}{24}(3cZ_r-2Z_p)
       +\tfrac{b_nZ_n}{24}(3cZ_p-2Z_r),
\]
\[
 Q(k,D_1)=\tfrac{a_n}{16}[X_n(cZ_r-6Z_p)+Z_ncX_r]
       +\tfrac{b_n}{16}[X_n(6Z_r-cZ_p)-Z_ncX_p].
\]
Applying the flat-torus operator to \eqref{eq:Wc} and \eqref{eq:Wd} gives
\[LW_c=-2Q(k,C),\qquad LW_d=-2Q(k,D_1).\]
The pure CC block has the geometric proof in
Proposition~\ref{prop:geometric-CC}. The DD and CD blocks are
independently reconstructed from the metric tensors in the
supplement. The corresponding expressions are given in
\cite[Equations (16), (19)]{BH}. To see that the rational replacement in $E_2$ preserves the last identity,
write, in the parallel $(m_3,m_4)$ frame on a flat torus,
$s_\theta=\sin2\theta$, $c=\cos2\theta$ and
$S_\phi=q_{1z}q_{2x}+q_{1x}q_{2z}$. Put
$p=\cos\theta\,q_1-\sin\theta\,q_2$ and
$r=\cos\theta\,q_1+\sin\theta\,q_2$, where $(q_1,q_2,n)$ is an
orthonormal frame and $\phi$ rotates its first two vectors within $n^\perp$.
Then $(m_3,m_4)=(\partial_\phi,\partial_\theta)$.
Define
$J=\sqrt3\arctan(s_\theta/\sqrt3)$. Then
$\partial_\phi^2S_\phi=-4S_\phi$ and
$J''=-12s_\theta(4+c^2)/D^2$. The former $33$ component is
$-JS_\phi n_z^2/36$, and the new $44$ component is
$-s_\theta S_\phi(4+c^2)n_z^2/(12D^2)$. Applying the flat-torus
linear curvature operator gives the same value
$-s_\theta S_\phi(4+c^2)n_z^2/(6D^2)$ for both. Thus the difference
has zero first curvature variation on every background zero plane.
The effective mixed second coefficient is unchanged.
These even identities therefore give
$V_{cc}^{(2)}=V_{cd}^{(2)}=0$ and the conservative bound
$|V_{dd}^{(2)}|\le13\rho/36$ in the $(m_3,m_4)$ normalization. The latter follows
from \cite[(16)]{BH}. The first two coefficients there are
$(4\pm4c-2c^2)/(24(2\pm c)^3)$, each bounded in modulus by $1/4$.
Their axis factors sum to at most $\rho$. The remaining coefficient is
$c(2+c^2)/(3D^2)$, bounded by $1/9$. Cauchy--Schwarz and $X\perp Z$
bound its combined axis product by $\rho$ as well. Their sum is
$(1/4+1/9)\rho=13\rho/36$.
The accompanying calculation also obtains the stronger $7\rho/36$,
which is not needed. Lemma~\ref{lem:second} contributes
$55\rho/192$ after the factor-four conversion. Therefore
\[
 V^{(2)}\ge\left(\frac{55}{192}-\frac{13}{576}\right)\rho
                         =\frac{19}{72}\rho.
\]
The mixed and even identities have also been reconstructed directly
by the redundant formula. The complete axis polarization checks
36 $k,C$ identities, 54 $k,D_1$ identities, 15 quartic CC
identities, 36 bidegree $(2,2)$ DD identities, and 30 bidegree
$(1,3)$ CD identities. Their interpolation matrices are unisolvent
with exact ranks $6,10,15$. The relative angle is symbolic throughout.
The program is \path{verification/check_mixed_terms.py}.
The identities give $V^{(2)}=0$ on the indicated lifted torus, so the
strict lower bound elsewhere identifies the complete zero set.
\end{proof}

\section{The exact third correction and global positivity}
\label{sec:correction}
The preceding section leaves only the tangent lift of $\Sigma$
unopened at order two. We first identify its effective third
coefficient, including the plane motion. We then realize the
finite operator of Section~\ref{sec:finite-principle} with seven
explicit rational rotations.
\subsection{The source and the first plane motion}
Let $R_s$ be the global covariant curvature tensor of $h+sH_1+s^2H_2$,
expanded as $R_0+sR_1+s^2R_2+s^3R_3+O(s^4)$.
On $\Sigma$ put
\[
 b_0=K_Z\wedge(-J_Z),\qquad b_1=\tfrac v2 K_Z\wedge K_X.
\]
The effective third numerator on $\Sigma$ is the restriction of the global scalar
\begin{equation}\label{eq:source}
 S=R_3(b_0,b_0)+2R_2(b_1,b_0)+R_1(b_1,b_1).
\end{equation}
This formula specifies $S$ without coordinates or a singular plane Hessian.
The first plane displacement due to $k$ and $C$ vanishes on $\Sigma$ since simultaneous
reflection in $Z^\perp$ is an isometry for $h+sk+suC$, fixes $\Sigma$,
and changes the normal graph variable to its negative. Only $D_1$ supplies
the tilt, giving the above $b_1$. The plane is spanned by
$K_Z,-J_Z+svK_X/2$, so there is no omitted quadratic wedge term from the
first-order graph. The actual minimizing graph can also contain
$s^2z_2$. Its contribution to the third coefficient is
$(Hz_1+r)\cdot z_2=0$ by first-order stationarity. Consequently using
only the displayed first-order graph still gives the minimum's third
coefficient. This conclusion does not follow from the wedge observation
alone.

There is a necessary comparison with the global normal minimization used
below. At generic points, fixed-base vertical plane directions and a
tubular normal complement to $\mathcal Z$ need not give the same third
coefficient. Indeed changing complements can change it by $d_{\mathcal Z}U_2(W)$
for a smooth first-order displacement $W$ along $\mathcal Z$. Here
$U_2\ge0$ and $U_2=0$ on the entire lifted $\Sigma$, so
$d_{\mathcal Z}U_2=0$ there. Consequently the third coefficient on this
critical lift is complement-independent and equals the fixed-base value.
The smooth global formula \eqref{eq:source} and density extend that value
through $\Delta_\pm$. The fixed-$h$ area normalization multiplies it by
three. Terms from differentiating the area factor multiply the vanishing
first and effective second coefficients on the critical lift.

\subsection{The finite rotation operator}
\label{sec:exact-circle}
The first two tensors remain exactly \eqref{eq:H12}, with
$u=1,v=1/4$. The only new term is at order three. This preserves
all lower-order identities while changing the final response.

Let $\mathrm R_\gamma$ rotate both sphere factors through angle $\gamma$
about $Z$. For a scalar function write
$\mathrm U_\gamma f=f\circ\mathrm R_\gamma$ and let $\mathrm D$ be
the infinitesimal generator. On the equatorial torus $\Sigma$, put
\[
 \phi=(\alpha+\beta)/2,\quad \theta=(\beta-\alpha)/2,
 \qquad h|_\Sigma=\tfrac13d\phi^2+d\theta^2.
\]
Here $\mathrm D=\partial_\phi$, $K_Z=\partial_\phi$ and
$J_Z=-\partial_\theta$. Although $(\phi,\theta)$ have a joint period
lattice, all formulas below descend from the circle angles
$(\alpha,\beta)$ and the globally defined group action.

\begin{lemma}[Global finite harmonic support]\label{lem:finite-support}
Extend \eqref{eq:source} to a scalar $S$ on all of $M$ using
exactly the same fields and curvature coefficients, without dividing by
the area of $b_0$. Then $S$ is smooth and rational globally,
and its circle frequencies under $\mathrm U$ satisfy $|m|\le3$.
\end{lemma}
\begin{proof}
All the tensors $h,H_1,H_2$ are global rational tensors and $h$ is
positive definite. The parameter coefficients of its curvature are
finite algebraic expressions in their spatial two-jets and the inverse
of $h$. Proposition~\ref{prop:frame} supplies a rational inverse on the
tangent quotient with nonsingular augmented matrix everywhere. Thus the
curvature coefficients and their contractions defining $S$
are smooth rational functions. In particular this definition is valid
where $K_Z$ or $J_Z$ vanishes, or their wedge degenerates.

Under simultaneous rotations about $Z$, $h$ has degree zero, $H_1$ has
angular degree at most one and $H_2$ at most two. This follows directly
from the displayed formulas since $k$ is linear in $a,b$, $D_1$ is linear in
$X$, $C$ has degree zero, and each second tensor involves at most two
of these rotating axes. The scalar $c$, the fixed axis $Z$ and the
denominator $4-c^2$ are invariant. Here angular degree means the
largest circle frequency in the pullback of a tensor, so this statement
is independent of a choice of tensor coordinates.

The curvature coefficient $R_j$ is a sum of natural multilinear
expressions of parameter weight $j$ in $H_1,H_2$, with $H_1$ of weight
one and $H_2$ of weight two. Inverting $h+tH_1+t^2H_2$ by a finite
parameter recursion proves this assertion without an analyticity
assumption in the spatial variables. Differentiation and contraction
commute with pullback, so $R_j$ has angular degree at most $j$.
The bivector $b_0$ is invariant and $b_1$ has angular degree at most
one. The three terms in \eqref{eq:source} therefore each have degree
at most three. This is a global assertion, not an extrapolation from
the equator.
\end{proof}

To make the operator concrete, we pair each rotation with its
inverse. This leaves four real weights to determine. A quarter
turn and two rotations from the $3$--$4$--$5$ triangle give small
rational matrices. Solving the four multiplier equations at
frequencies $0,1,2,3$ gives the weights below. Choose angles
$\gamma_a,\gamma_b$ with
\[
 (\cos\gamma_a,\sin\gamma_a)=(3/5,4/5),\qquad
 (\cos\gamma_b,\sin\gamma_b)=(-3/5,4/5).
\]
Their rotation matrices, rather than the angles, are used. Define
\begin{align}
 \mathrm T={}&-\tfrac{47}{36}I
 -\tfrac{527}{648}(\mathrm U_{\pi/2}+\mathrm U_{-\pi/2})\notag\\
 &+\tfrac{575}{1296}(\mathrm U_{\gamma_a}+\mathrm U_{-\gamma_a})
 +\tfrac{1325}{1296}(\mathrm U_{\gamma_b}+\mathrm U_{-\gamma_b}).
 \label{eq:finite-T}
\end{align}
The zero-frequency projector on the same finite harmonic space is
\begin{equation}\label{eq:finite-P0}
 \mathrm P_0=-\tfrac7{36}(\mathrm U_{\pi/2}+\mathrm U_{-\pi/2})
 +\tfrac{25}{72}(\mathrm U_{\gamma_a}+\mathrm U_{-\gamma_a}
                   +\mathrm U_{\gamma_b}+\mathrm U_{-\gamma_b}).
\end{equation}

For $d=3$ we obtain the following explicit form of Lemma~\ref{lem:general-stencil}.

\begin{lemma}[Exact finite inverse]\label{lem:finite-inverse}
On circle frequencies $-3,\ldots,3$,
\[
 \mathrm T(e^{im\phi})=
 \begin{cases}0&m=0,\\-2e^{im\phi}/m^2&m\ne0,\end{cases}
 \qquad
 -\tfrac12\mathrm D^2\mathrm T=-(I-\mathrm P_0).
\]
All seven rotation matrices and weights are rational. The sum of the
absolute weights of $\mathrm T$ is $475/81<6$.
\end{lemma}
\begin{proof}
For $m=0,1,2,3$, substitute the seven complex circle numbers
$1,\pm i,(3\pm4i)/5,(-3\pm4i)/5$ in the two stencils. Their symbols
are respectively $(0,-2,-1/2,-2/9)$ and $(1,0,0,0)$. Negative
frequencies follow by conjugation. Multiplication by $m^2/2$ gives
the operator identity, and summing absolute rational weights gives
the norm bound. This is seven-point exact interpolation on a known
harmonic space, not a quadrature approximation for arbitrary functions.
\end{proof}

To complete the proof we need the mean of the source and the first displacement of the plane. We include the second Fourier coefficient used in Section~\ref{sec:scalar-obstruction}.

\begin{lemma}[Source coefficients and plane stationarity]\label{lem:zero-mode-source}
For the tensors $h,H_1,H_2$ of \eqref{eq:H12}, the identities
\eqref{eq:two-source-modes} hold. In particular,
\[
 \left.\mathrm P_0 S\right|_\Sigma
   =\frac1{576}+\frac{25}{2}(p_xr_y-p_yr_x)
   =\frac1{576}+25\sin\theta\cos\theta.
\]
The first-order moving-plane stationarity equations hold in all four
plane-graph directions for $b_1=K_Z\wedge K_X/8$.
\end{lemma}
\begin{proof}[Exact algebraic verification]
We use Proposition~\ref{prop:contracted-redundant} to compute the
numerator in the six global rotation fields. For the spatial input
jets, evaluate the complete tensors in latitude coordinates
\[
 p=(\cos u\cos\alpha,\cos u\sin\alpha,\sin u),\qquad
 r=(\cos v\cos\beta,\cos v\sin\beta,\sin v)
\]
at $u=v=0$, with $\alpha=\phi-\theta$ and
$\beta=\phi+\theta$. This is a way to supply values and derivatives.
We use the redundant Gram matrix and
the ordered derivatives along the six rotation fields.

The background pseudoinverse is the polynomial matrix $Q_0$ in
Appendix~\ref{sec:contracted-redundant}. Since the three tangential
connection covectors vanish at order zero on $\Sigma$, only
$Q_1=-Q_0G_1Q_0$ is needed beyond $Q_0$. Substitute
$X=K_Z$ and $Y=-J_Z+sK_X/8$ in the contracted formula and do the
arithmetic in
$\mathbb Q(i)(t)[z,z^{-1}]$, where $t=\tan(\theta/2)$ and
$z=e^{i\phi}$. The coefficients of orders zero, one and two are
zero. The zero and second $\phi$ modes at order three are exactly
\eqref{eq:two-source-modes}.

The four plane-stationarity equations are obtained by exact finite
polarization in the two normal directions of each plane vector.
All four residuals vanish for the displayed first-tilt curve,
as in the independent latitude calculation. No saved plane Hessian is used.

The redundant source and stationarity implementations are
\path{verification/rebuild_cubic_source.py} and
\path{verification/check_critical_tilt.py}.
The coordinate implementation in
\path{verification/independent/coordinate_critical_global.py}
transcribes both endpoint metrics separately, reconstructs all seven
cubic modes and checks all four first-order graph-stationarity
residuals. It imports neither the redundant curvature engine nor a
saved Hessian. Section~\ref{sec:verification} distinguishes this check
from the same-input comparison program and gives their precise scope.
Smoothness extends the identities through the angle-chart
endpoints. Further details are in Section~\ref{sec:verification}.
\end{proof}

For a geometric derivation of the first displacement and the mean
of $S$ see Appendix~\ref{auditC}. The second Fourier coefficient
in \eqref{eq:two-source-modes} is also used in the proof of
Theorem~\ref{prop:no-rational-poisson}.
\subsection{The correction and the proof of positivity}
Lemma~\ref{lem:tensor-response} supplies the geometric response
needed by Theorem~\ref{prop:finite-orbit-criterion}. We now correct
the invariant source by the simplest polynomial suggested by
\eqref{eq:two-source-modes}.
Set the global polynomial
\begin{equation}
 \chi_0=-\frac{25}{8}(p_xr_y-p_yr_x),
 \qquad
 \boxed{H_3^{\rm ex}=6\chi_0h+(\mathrm T S)(J_Z^\flat)^2.}
 \label{eq:exact-H3}
\end{equation}
This formula uses seven evaluations of one explicitly defined rational
scalar. It contains no unknown solution of a differential equation.
On $\Sigma$ the corrected reduced third numerator is exactly
\begin{align*}
 S+LH_3^{\rm ex}
 &=S-(I-\mathrm P_0)S
                         -\Delta_\Sigma\chi_0\\
 &=\frac1{576}+\frac{25}{2}\sin2\theta
                         -\frac{25}{2}\sin2\theta
 =\frac1{576}.
\end{align*}
Only the zero-frequency identity of Lemma~\ref{lem:zero-mode-source}
is needed. None of the nonzero-frequency source coefficients need be
listed, integrated or approximated.

\begin{proof}[Proof of Theorem~\ref{thm:exact-main}]
Global rational smoothness follows from Lemma~\ref{lem:finite-support},
the rational rotations and the global musical form $J_Z^\flat$.
The tensors are bounded on compact $M$, so $g_s$ is positive
definite for sufficiently small $|s|$.

Apply the compact normal-bundle criterion to the fixed-$h$-area
curvature on the entire Grassmann bundle. Lemma~\ref{lem:background}
gives its compact Morse--Bott zero manifold, including both diagonals.
The first coefficient vanishes. Lemma~\ref{lem:coupling} gives
$A_2\ge0$ with zero set exactly the tangent lift of $\Sigma$.
On this lift $A_3=3/576=1/192$, by the exact correction and the
background area $|K_Z\wedge(-J_Z)|_h^2=1/3$. The preceding discussion
of moving-plane stationarity and change of transverse complement
justifies this identification, including its extension through the
diagonals. Corollary~\ref{cor:curvature-criterion} proves positivity
for every point and every two-plane, uniformly for small $s>0$.

For the asymptotic minimum, the normal minimum is uniformly
$s^2A_2+s^3A_3+O(s^4)$. Evaluating this normal minimum over a point of the critical lift
gives an upper limit $1/192$ after division by $s^3$.
At a global minimizing sequence, the positive background gap forces
the sequence into the normal tube. Boundedness of the cubic term and
this upper bound imply $A_2=O(s)$, hence every limiting zero-section
point belongs to $\{A_2=0\}$. Since $A_2/s\ge0$, the lower limit is
at least $1/192$. The squared area ratio of $g_s$ to $h$ is
uniformly $1+O(s)$. Converting to sectional curvature does not change
the limit.
\end{proof}

\subsection{Recovering the global coefficient matrix}

For completeness we collect the tensors into a single global
matrix. This makes the finite nature of the construction explicit
and gives an alternative way to recover its values and derivatives.
With $\vartheta=(\beta,\gamma)^T$ as above, write
$g_s=\vartheta^TF_s\vartheta$. The distinction between this
coefficient matrix and the actual Gram matrix is explained in
Appendix~\ref{sec:frame}.

Put
\[
 L=(I_3\ I_3),\quad M=(I_3\ {-I_3}),\quad
 P=2I_3-pp^T-rr^T,\quad W=(I_3+P)^{-1},\quad B=rr^T-pp^T.
\]
The background coefficient and the coefficients of its musical forms are
\[
 F_0=\tfrac12(I_6-L^TWL),\qquad
 k_w=\tfrac12L^TWw,\qquad
 j_w=\tfrac12(M^Tw-L^TWBw).
\]
Thus $h=\vartheta^TF_0\vartheta$,
$K_w^\flat=k_w^T\vartheta$, and $J_w^\flat=j_w^T\vartheta$.
Also
\[
 a_Z=h(K_Z,K_Z)=\tfrac12Z^T(I-W)Z,\qquad
 b_X=h(J_X,J_X)=\tfrac12X^T(P-BWB)X.
\]
Let $F^{(1)}$ and $F^{(2)}$ be the matrices in
\eqref{eq:F1} and \eqref{eq:F2}, and let $F^c,F^d$ be the block
matrices in \eqref{eq:Wc} and \eqref{eq:Wd}. For column vectors write
$x\odot y=(xy^T+yx^T)/2$. Define
\[
 C_F=k_Zk_Z^T,\quad D_F=k_X\odot j_Z,\quad
 (C_2)_F=a_ZC_F,\quad (D_2)_F=(b_X/12)j_Zj_Z^T,
\]
\[
 (E_2)_F=-\frac{(Z_rX_r-Z_pX_p)(4+c^2)}{12(4-c^2)^2}j_Zj_Z^T
 +\frac{Z_r^2-Z_p^2}{2(4-c^2)}k_X\odot k_Z.
\]
Then a complete global coefficient matrix is
\[
 \boxed{\begin{aligned}
 F_s={}&(1+6s^3\chi_0)F_0
 +s(F^{(1)}+uC_F+vD_F)\\
 &+s^2\{F^{(2)}+uF^c+vF^d
       +u^2(C_2)_F+v^2(D_2)_F+2uv(E_2)_F\}\\
 &+s^3(\mathrm T S)j_Zj_Z^T.
 \end{aligned}}
\]
Every entry is a global rational function with rational coefficients for
the finite tensor prescription. No arctangent, root, singular orbit coordinate,
independently assigned derivative, or local gluing occurs.

If $S$ denotes the six rotation fields, their round Gram matrix is
\[
 \Pi=\vartheta(S)=\operatorname{diag}(I-pp^T,I-rr^T).
\]
Consequently their actual $g_s$-Gram matrix and inverse on the tangent
quotient are
\[
 \boxed{G_s=\Pi F_s\Pi,\qquad
 G_s^\dagger=(G_s+I-\Pi)^{-1}-(I-\Pi).}
\]
This distinction prevents an extra or missing pair of projectors. The
unprojected $F_s$ need not be positive on the two redundant directions.
The background already illustrates why positivity is imposed on the
tangent quotient, not all of the coefficient space.

The finite construction is explicit without expanding its potentially
large polynomial numerator. To compute $S$, set
$G(t)=G_0+tG_1+t^2G_2$ and $A_0=G_0+I-\Pi$. The coefficients of
the augmented inverse satisfy
\[
 B_0=A_0^{-1},\qquad
 B_n=-B_0\sum_{j=1}^{\min(2,n)}G_jB_{n-j}\quad(1\le n\le3).
\]
The pseudoinverse coefficients are $B_0-I+\Pi,B_1,B_2,B_3$.
Use these parameter coefficients in
Proposition~\ref{prop:contracted-redundant}, retaining the true ordered
first and second spatial derivatives of the Gram matrix. Contract
with the constant rotation-field representatives of $K_Z$ and
$-J_Z+tK_X/8$, and extract the cubic coefficient. The seven rational
rotations then give $H_3^{\rm ex}$. No spatial derivatives of the
pseudoinverse are needed in this prescription. On the critical torus,
the vanishing background tangential connection covectors further
reduce the inverse coefficients needed to $Q_0,Q_1$, as explained in
Appendix~\ref{sec:contracted-redundant}.

This is a finite sequence of differentiation, matrix inversion and
rational arithmetic on specified tensors. The source is computed
from $h,H_1,H_2$ before introducing $H_3$, so the definition is not
circular. All inverses are taken at the positive background. No
additional denominator can vanish on $M$.
\subsection{A compact interval of admissible profiles}
\label{sec:profile-interval}

The cubic profile was chosen by two curvature conditions. It is
also useful to consider a linear profile. Their
interpolation gives a family on which both positivity and intrinsic
separation can be studied. Put
\begin{equation}\label{eq:profile-interval}
 f_0(c)=\frac{1181}{72}c,\quad
 f_1(c)=\frac{2459}{216}c+\frac{271}{162}c^3,\quad
 f_\zeta=(1-\zeta)f_0+\zeta f_1,\qquad 0\le\zeta\le1.
\end{equation}
Let $H_{2,\zeta}$ be \eqref{eq:H12} with this profile in
\eqref{eq:F2}. $H_1$ and all the other second tensors are unchanged.
Define $S_\zeta$ by \eqref{eq:intro-source} using $H_{2,\zeta}$,
and put
\begin{equation}\label{eq:profile-family}
 H_{3,\zeta}=6\chi_0h+(TS_\zeta)(J_Z^\flat)^2,\qquad
 g_{s,\zeta}=h+sH_1+s^2H_{2,\zeta}+s^3H_{3,\zeta}.
\end{equation}
Here $T$ and $\chi_0$ are exactly the finite operator and polynomial
in \eqref{eq:finite-T} and \eqref{eq:exact-H3}. In particular the
principal construction above is $g_s=g_{s,1}$. The coefficients lie
in $\mathbb Q(\zeta)(p,r)$ and are numerical rational coefficients
when $\zeta$ is rational. The positivity argument also allows real $\zeta$.

The second coefficient depends linearly on a second repair, and
the cubic source is affine in that repair when $H_1$ is fixed.
These two observations give uniform positivity on the compact
profile interval.

\begin{lemma}\label{lem:profile-uniform}
There is $s_*>0$, independent of $\zeta\in[0,1]$, such that
$g_{s,\zeta}$ has positive sectional curvature for $0<s<s_*$.
For the fixed-$h$ normalized normal minimum,
\[
 \mathcal A_{2,\zeta}\ge\frac{511+249\zeta}{960}\rho,
 \qquad
 \mathcal A_{3,\zeta}|_{T\Sigma}=\frac1{192}.
\]
Moreover $\min K_{g_{s,\zeta}}/s^3\to1/192$ uniformly in $\zeta$.
\end{lemma}
\begin{proof}
The odd mixed coefficient is
$E_\zeta=(1-\zeta)E_0+\zeta E_1$, where
\[
 E_0=\frac{c(1-c^2)(516c^2+17344)}{72(16-c^2)},\qquad
 E_1=\frac{200c^3(1-c^2)}{9(16-c^2)}.
\]
Let $x=|c|=t/(1+t)$ with $t\ge0$. With $P,E_0$ as in
Lemma~\ref{lem:second} and the preceding display, multiply $P-|E_0|/2-1/20$ by
$720(16-x^2)(1+t)^6$ to obtain
\[
 118144+622144t+1184216t^2+962444t^3+
 t^4(267621-14502t+285t^2).
\]
The quadratic has negative discriminant. The endpoint $x=1$
follows by continuity. Hence $P-|E_0|/2\ge1/20$.
The cubic bound is $55/768$ by
Lemma~\ref{lem:second}. Convexity of absolute value therefore gives
\[
 P-|E_\zeta|/2\ge(1-\zeta)/20+55\zeta/768.
\]
After the factor-four conversion and the $13\rho/576$ even loss,
this gives $(511+249\zeta)\rho/2880$ in the $(K_n,-J_n)$ numerator,
or the stated fixed-$h$ bound.

Only parameter-weight three terms contribute to $S_\zeta$.
Since $H_2$ has weight two, it occurs at most once in such a term.
The inverse recursion and spatial differentiation preserve this
affine dependence. Hence $S_\zeta=(1-\zeta)S_0+\zeta S_1$ globally.
The two critical sources agree on $\Sigma$, as verified
by the two endpoint calculations. Thus the critical source,
the first plane tilt and its corrected cubic constant are the
same for every profile. The global frequency bound also remains
three, because $c$ is invariant under simultaneous rotations.

The complete metric family is smooth on a two-sided parameter
interval and the compact product $[0,1]\times M$. Apply the normal
minimization argument of Theorem~\ref{thm:compact-criterion} with
this extra compact parameter. Its positive Hessian bound, second
gap, critical cubic and remainder estimates can all be chosen
uniformly. The proof of Theorem~\ref{thm:exact-main} then gives
uniform positivity. For the asymptotic, use an arbitrarily small
neighborhood on which the cubic is at least $1/192-\epsilon$,
uniformly in $\zeta$. The quadratic gap controls its complement.
Evaluation on the verified first-tilt planes gives the matching
upper limit. The metric-area ratio tends uniformly to one.
\end{proof}

\section{Further deformations of the second tensor}\label{profiles}

Let us consider the change in the curvature when we replace
$f_\zeta$ by $f_\zeta+f$. By \eqref{eq:F2} the corresponding
change in the second tensor is
\[
 D(f)= f(c)(\beta_1\odot\gamma_2+\beta_2\odot\gamma_1).
\]
Here $c=\cos\delta$, $0\le\delta\le\pi$. Let $T_m$ be the Chebyshev
polynomial satisfying $T_m(\cos\delta)=\cos m\delta$. For
$\lambda\in Q$ set
\[
 m_j=41j,\quad b_j=2^{-m_j^2},\qquad
 u_\lambda(c)=\sum_{j\ge1} b_j\lambda_j(1-c^2)^6T_{m_j}(c).
\]
Fix a rational number $0<\kappa\le1$ once and for all. For
$0\le\zeta\le1$ and $\lambda\in Q$ put
\begin{equation}\label{family}
 g(s,\zeta,\lambda)=h+sH_1+s^2\{H_{2,\zeta}+\kappa D(u_\lambda)\}
                         +s^3H_{3,\zeta}.
\end{equation}
In particular $g(s,\zeta,0)=g_{s,\zeta}$. We retain the third
tensor of \eqref{eq:profile-family}. The Chebyshev recurrence gives exponential growth at
most on any fixed complex disk. Hence $u_\lambda$ is entire in $c$,
and on bounded closed $s$-intervals the family is compact in every $C^k$ norm with continuous dependence
on the product parameters. The metrics are real analytic in space.
Rational parameters with finite support give a dense subfamily with
rational formulas.

\begin{proposition}\label{prop:positive-cone}
The positivity and the uniform limit asserted in Theorem~\ref{main}
hold for \eqref{family}.
\end{proposition}
\begin{proof}
On the flat torus with normal $n$ put
$U=(n\times p,0)$ and $V=(0,n\times r)$.
Their $h$-area squared is $1/12$. Write $\rho=n_1^2+n_2^2$.
The mixed entry of $D(f)$ is $f n_1 n_2$ and its diagonal entries
vanish on this torus. By total geodesy and the first variation of its
intrinsic Gauss curvature, the linearized fixed-$h$ area curvature is
\begin{equation}\label{linear}
 L_hD(f)=12n_1n_2\{cf'-(1-c^2)f''\}
       =-12n_1n_2\,\partial_\delta^2 f(\cos\delta).
\end{equation}
Here $L_h$ means linearization at $h$ followed by evaluation at the
specified flat plane. A tensor added at order two changes the reduced
second coefficient by this same expression, since the first normal
displacement is unchanged. Its absolute effect is at most
$6\kappa\rho\sup_\lambda\|\partial_\delta^2u_\lambda(\cos\delta)\|_\infty$.
This coefficient of $\rho$ is less than $511/1920$. Indeed, the absolute
Fourier coefficients of $\sin^{12}\delta\cos(m\delta)$ sum to at most
one, hence the coefficient is bounded by
$6\sum_{m\ge41}(m+12)^2 2^{-m^2}\le 6\sum_{m\ge41}2^{-m}$.
By Lemma~\ref{lem:profile-uniform} the initial lower bound is $(511+249\zeta)\rho/960$.
The critical set remains exactly the tangent lift of
$\Sigma=(S^2\cap Z^\perp)^2$.

It remains to consider the third coefficient.
Along $\Sigma$, $D(f)(T,\cdot)=0$ for all tangent $T$. Also
$(\nabla_N^h D(f))(T,T')=0$ for tangent $T,T'$ and arbitrary $N$,
since each product has two factors annihilating the tangent space.
The induced metrics agree exactly. The covectors
$g(\nabla_T^g T',\cdot)$ agree by Koszul, including the normal
derivative term just checked. Subtracting the identical induced
connection with its index lowered gives identical conormal second
fundamental forms. These are $O(s)$ since $\Sigma$ is totally geodesic
at zero. Contracting them with inverse metrics differing by $O(s^2)$
changes the Gauss correction by $O(s^4)$.

By Lemma~\ref{lem:zero-mode-source} the initial plane and its first
displacement are represented by
$b_0=K_Z\wedge(-J_Z)$ and $b_1=K_Z\wedge K_X/8$.
The additional mixed term at weight three is proportional to
$DR_h[D(f)](b_1,b_0)$. It vanishes by simultaneous reflection across
$Z^\perp$, which preserves $h,D(f),b_0$ and reverses $b_1$.
Here $R$ in the derivative denotes the covariant curvature form on
bivectors. Thus the changes in the reduced coefficients through order three vanish on the critical lift. The stationarity cancellation of the second plane displacement
and the change of normal complement follow from
Proposition~\ref{prop:transverse}. Indeed,
the latter adds a derivative of the reduced second coefficient, zero
at its minimum. Continuity covers $p=\pm r$.

It follows that the critical third coefficient is still $1/192$.
The normal minimum has a uniform expansion
$s^2 A_2+s^3 A_3+O(s^4)$ by compactness and the invertible normal
Hessian. Outside the normal tube there is a positive background gap.
Inside, $A_3$ is positive near the critical lift and $A_2$ has a
positive lower bound off that neighborhood. This proves uniform
positivity. For the upper bound evaluate the \emph{normal minimum} over a point
of the critical lift, equivalently use the first-tilt plane
$\operatorname{span}\{K_Z,-J_Z+sK_X/8\}$ at a regular critical point.
The unmoved plane can retain a positive quadratic term, as computed
in Appendix~\ref{auditH}. At a minimizer $A_2=O(s)$, so compactness forces every
limit onto that lift, giving the matching lower bound since $A_2\ge0$.
The ratio of the varying to the fixed squared area is $1+O(s)$.
\end{proof}

\section{The first variation and the isometry group}\label{sec:nonisometry}
The complete zero-plane description in Lemma~\ref{lem:zeros}
allows us to identify all background isometries, including the
disconnected components. This is necessary because an isometry
between two finite metrics need not approach the identity.
\begin{proposition}\label{prop:full-group}
Every isometry of $h$ belongs to the group generated by
\[
 d_R(p,r)=(Rp,Rr)\quad(R\in O(3)),\qquad
 \alpha(p,r)=(-p,r),\qquad \sigma(p,r)=(r,p).
\]
Equivalently every such isometry is one of
$d_R$, $d_R\sigma$, $d_R\alpha$, $d_R\alpha\sigma$.
\end{proposition}
\begin{proof}
First these maps are actual isometries. For example the global
coefficient expression for the background is
\[
 h=\tfrac12\vartheta^T(I_6-L^TWL)\vartheta,
 \quad L=(I_3\ I_3),\quad W=(3I-pp^T-rr^T)^{-1}.
\]
The independent antipodal maps leave $\vartheta$ and $W$ unchanged,
factor exchange permutes the two blocks, and simultaneous orthogonal
maps conjugate $W$ while transforming both blocks of $\vartheta$ by
$\det(R)R$. These transformations preserve the displayed tensor.

By \eqref{eq:zeros}, the union $\Delta_+\cup\Delta_-$ is intrinsically
characterized by having more than one zero sectional curvature plane.
An isometry therefore permutes its two connected components. The
induced metric on either component, parametrized by $p\mapsto(p,\pm p)$,
is $q_{S^2}/3$. Thus after composition with $\alpha$ if needed and then
some $d_R$, any background isometry can be made to fix $\Delta_+$
pointwise.

Let $F$ fix $\Delta_+$ pointwise, and work at $(p,p)$. Its derivative
is the identity on $T\Delta_+=\{(v,v):v\perp p\}$ and is an orthogonal
map $T$ on $\nu\Delta_+=\{(v,-v):v\perp p\}$.
For every tangent line $\ell\subset p^\perp$, the corresponding zero
plane is
\[
 \Pi_\ell=\{(v,v):v\in\ell\}\oplus
           \{(v,-v):v\in\ell\}.
\]
Its intersection with $T\Delta_+$ is the first line and determines
$\ell$. Since $dF$ fixes that line and permutes zero planes, it must
preserve each $\Pi_\ell$. Hence $T$ preserves every line in a
two-dimensional Euclidean space and therefore $T=I$ or $T=-I$.
In the first case $F$ fixes a point with identity derivative, so $F=I$.
In the second $\sigma F$ has that property, so $F=\sigma$.
Here we use the elementary uniqueness of a Riemannian isometry from
its first jet on a connected manifold, by exponential coordinates.
This proves the classification, including all disconnected components.
\end{proof}

\subsection{The odd part of the first variation}
We retain $h,C,D_1$ and the notation of
Section~\ref{sec:construction}. The linear dependence of the
affine tensor on its two axes gives
$k(a,b)=K_1(a)+K_2(b)$. Our fixed choice is $k(e_1,e_2)$.
This linear dependence will allow us to isolate one axis by a
group average without imposing symmetry on a possible coordinate
change.
The two Brendle--Hung odd tensor families, with axes allowed to vary for comparison,
are
\begin{align*}
 A(w)&=\tfrac65(2-c)K_{p+r}^\flat\odot K_w^\flat
 -2(1-c)(2+c)K_{r-p}^\flat\odot J_w^\flat,\\
 B(w)&=\tfrac65(2+c)K_{r-p}^\flat\odot K_w^\flat
 -2(1+c)(2-c)K_{p+r}^\flat\odot J_w^\flat.
\end{align*}
These are the first two components of \cite[Equation (7)]{BH}.
Let $\Bcal=\{A(v)+B(w):v,w\in\mathbb R^3\}$.
\begin{lemma}\label{lem:invariant-B}
$\Bcal$ is invariant under the whole group $G=\operatorname{Iso}(h)$.
The simultaneous antipodal map $\mathcal A(p,r)=(-p,-r)$ is central
in $G$. The tensors in $\Bcal$, and $k$, are odd under $\mathcal A$. The tensors $h,C,D_1$ are even.
\end{lemma}
\begin{proof}
Direct pullback of the displayed formulas gives
\[
 d_R^*A(w)=A(R^Tw),\quad d_R^*B(w)=B(R^Tw),\quad
 \alpha^*A(w)=B(w),\quad\alpha^*B(w)=A(w),
\]
and $\sigma^*A(w)=A(w)$, $\sigma^*B(w)=-B(w)$.
For the first identity each musical rotation form contributes a
$\det R$ factor, which cancels between the two factors. These
identities prove invariance by Proposition~\ref{prop:full-group}.
Centrality and the parities follow either from these generators or
directly from the tensor formulas.
\end{proof}

Let $\mathcal K_j$ be the image of $V\mapsto\Lie_Vh$ from $H^{j+1}$ to
$H^j$ and let $P$ be the $L^2(h)$ orthogonal projection onto
$\mathcal K_0^\perp$. We use $\mathcal K=\mathcal K_6$ for $H^6$
limits, with $\ker(P|_{H^6})=\mathcal K_6$ by elliptic regularity. The adjoint
composition is elliptic. The image is closed from $H^7$ to $H^6$,
$P$ is bounded on $H^6$, and
$\|V\|_{H^7}\le C\|\Lie_V h\|_{H^6}$ on the orthogonal complement
of the Killing fields. These facts follow by the elliptic estimate
and compactness, or by inversion of the adjoint composition off its
kernel. In particular $Ph=h$. By Proposition~\ref{prop:full-group} the elements of $G$ are
\[
 (p,r)\longmapsto(Rp,\eta Rr),\qquad R\in O(3),\quad\eta=\pm1,
\]
possibly composed with interchange of the factors.
Odd and even parts will always refer to $\mathcal A$.
Both projections commute with $G$ and $P$. We use $K_1(a),K_2(b)$
for the two summands in \eqref{eq:F1}, reserving $K_w$ for a vector
field. In this section $\ell$ denotes a linear functional.
\paragraph{A common test.}
For a tensor $\tau$ take its odd part and form the polar family
\[
 \tau_w=3\int_{O(3)}\langle Re_1,w\rangle(d_R)_*\tau^\odd\,\dd R,
 \qquad d_R(p,r)=(Rp,Rr)
\]
with probability Haar measure. For an equivariant polar family
$T(a)$ linear in $a$ this sends $T(a)$ to $(e_1\cdot a)T(w)$.
Use $p=\cos\theta\,q_1-\sin\theta\,q_2$,
$r=\cos\theta\,q_1+\sin\theta\,q_2$ in an oriented frame, $x_i=w\cdot q_i$,
$E_i=K_{q_i}$ and $E_4=\partial_\theta$. At $\theta=\pi/4$ divide
the entries of $\tau_w$ by $\cos\theta$ and take
\[
 \mathbf v=([11]_{x_1},[12]_{x_2},[13]_{x_3},[22]_{x_1},[33]_{x_1}),
 \qquad \ell=(1,4,6,1,3),\quad \psi=(1,2,0,1,0).
\]
A bracket here denotes the indicated linear coefficient. For a gauge
the averaged vector field divided by $\cos\theta$ has entries
$(f_1x_3,f_2x_3,f_3x_1+f_4x_2,f_5x_1+f_6x_2)$ by reflection in
the plane of $p,r$. The $f_i$ depend on $\theta$. The metric diagonal
at $\theta=\pi/4$ is $(1/4,1/4,1/3,1)$ with derivative
$(1/4,-1/4,0,0)$. Using $[E_i,E_j]=\epsilon_{ijk}E_k$ and
$E_ix_j=\epsilon_{ijk}x_k$ gives the gauge row
\[
 (f_5/4,-f_2/4,f_4/3+f_2/12,-f_5/4+f_2/2,-2f_4/3).
\]
Both functionals annihilate it. A constant multiple of $h$ disappears
already under the odd projection. Sobolev gauges between smooth
tensors are smooth by elliptic regularity.

For later use we give the values of this test on the families
occurring in Section~\ref{comparisons}. The rows are computed before
multiplication by the factor $e_1\cdot a$.
\begin{center}\small
\begin{tabular}{lrrrrrr}
\toprule
Family & 1 & 2 & 3 & 4 & 5 & $\ell\cdot\mathbf v$\\
\midrule
$K_1,K_2$ & $1$ & $-3$ & $-1/2$ & $-1$ & $5$ & $0$\\
Brendle--Hung $B$ & $0$ & $0$ & $0$ & $0$ & $0$ & $0$\\
Brendle--Hung $A$ & $3/10$ & $-1/10$ & $1/5$ & $-1/2$ & $0$ & $3/5$\\
Burago--Qiu $A_Q$ & $-3/16$ & $0$ & $-1/8$ & $3/16$ & $0$ & $-3/4$\\
Li--Petersen $L_x$ & $3/8$ & $0$ & $1/4$ & $-3/8$ & $0$ & $3/2$\\
Cavenaghi et al.\ $a$ & $3/16$ & $-9/640$ & $1/8$ & $-69/320$ & $0$ & $213/320$\\
Cavenaghi et al.\ $b'$ & $5/16$ & $0$ & $5/24$ & $-5/16$ & $0$ & $5/4$\\
\bottomrule
\end{tabular}
\end{center}
For example, at $\theta=\pi/4$ let $X_w=(w\times p,0)$ and
$Y_w=(0,w\times r)$. On $E_1,E_2,E_3$ their dual rows are
\[
 X_w^\flat=((x_1+x_2)/8,(x_1+x_2)/8,x_3/6),\quad
 Y_w^\flat=((x_1-x_2)/8,(x_2-x_1)/8,x_3/6).
\]
Adding and subtracting gives the $K,J$ rows. Substituting these
and \eqref{eq:F1} gives the indicated entries.
It follows from \eqref{eq:F1} that $G$ preserves the span of $K_1,K_2$. Indeed,
partial antipodes change the corresponding axis sign, exchange
interchanges the axes, and orthogonal maps rotate them.
Thus $\ell$ kills the test of every translate of $k$. In contrast
$\psi\cdot\mathbf v(K_1)=-6$. The map $(a,b)\mapsto Pk(a,b)$
is injective. Each summand is injective by equivariance and
irreducibility, and their images lie in opposite eigenspaces for
the first partial antipode.

\begin{proposition}\label{prop:infinitesimal}
We have $k\notin\Bcal+\Kcal$ and $A(e_1)+B(e_2)\notin\Kcal$.
\end{proposition}
\begin{proof}
Apply the averaging operator above to an equality
$k=A(v)+B(w)+\Lie_Vh$. This gives
$K_1(z)=v_1A(z)+w_1B(z)+\Lie_{\overline V(z)}h$ for every $z$,
where $\overline V$ is obtained by averaging the pushforwards
of $V$ with the same weight. Pairing the five entries with
$(5,14,12,5,6)$ gives $-18$ on the left and zero on the right.
For the second assertion the functional $\ell$ gives $3/5$ on
the left and zero on every Lie derivative.
\end{proof}

\subsection{The stabilizer of the first variation}
\begin{lemma}\label{stab}
The stabilizer in $G$ of $PH_1$ is exactly $\{1,F\}$. Moreover
$F^*g(s,\zeta,\lambda)=g(s,\zeta,\iota\lambda)$.
\end{lemma}
\begin{proof}
The odd part forces $(R^Te_1,\eta R^Te_2)=(e_1,e_2)$ without
exchange, and the corresponding swapped pair with exchange.
On every flat torus integrate the mixed $K_n,J_n$ entry using
normalized flat area. It kills a Lie derivative since the fields
are parallel and the torus totally geodesic. The even part of $H_1$
has constant mixed entry $n_1n_3/24$, since the squared lengths
are $1/3$ and $1$. Factor exchange reverses $J_n$. Exchange would
replace $n_1 n_3$ by $\pm n_2 n_3$, which is impossible.
Without exchange, $R^Te_3=e_3$ follows. This leaves precisely
the stated two possibilities.

For $F$, both rotation covectors transform by $-R$, $c$ changes sign,
$p_x,p_z$ stay fixed and $r_x,r_z$ change sign. Substitution in
the formulas for $W_c,W_d,C_2,D_2,E_2$ in Section~\ref{sec:construction}
fixes each tensor. In the two $W$ tensors the $22$ blocks are fixed
and the two sign changes in each $11$ term cancel. The polynomial
$f_\zeta$ is odd. Also $K_X,K_Z,J_Z$ change sign, so the bivectors
$b_0,b_1$ are fixed and the global cubic source is invariant.
The paired rotation operator commutes with reversal of circle angles
and $p_xr_y-p_yr_x$ is fixed. Thus $H_{3,\zeta}$ is invariant.
Finally $F^*D(f)=D(-f(-c))$, giving the claimed action since
$m_j$ has the parity of $j$.
\end{proof}

\section{An integral of the second variation}\label{sec:profile-separation}
Before proving the uniform assertion, we give an intrinsic way of
distinguishing the polynomial profiles. The integral below depends
only on the second variation of the normal minimum and the geometry
of $h$. It also distinguishes each fixed pair on an entire prescribed
positive branch. We first recall a consequence of the slice theorem.

\subsection{From first variations to finite metrics}
\label{sec:differentiable-slice}
Let $\nu_h$ be the $L^2(h)$ orthogonal complement of the Lie derivatives. We use the normal tube of Ebin \cite{Ebin}.
Ebin's Proposition~5.10 supplies the smooth local section of the
quotient by $G$. His Theorem~7.1 gives a slice for
$\mathcal D^{r+1}$ acting on $\mathcal M^r$, with $r>\dim M/2+2$,
and its second property reduces any intersection to $G$.
The normal-bundle construction in its proof and Corollary~7.3
supply the smooth equivariant tube. Theorem~7.4 passes to smooth
metrics. We take $r\ge6$ on our four-manifold, and increase it
when a later argument needs a prescribed $C^k$ estimate.
The lower-order pullback estimate in the proof below is derived
here using only the action with a loss of one derivative.
\begin{lemma}[Expansion in a slice]
\label{lem:differentiable-slice}
Fix an integer $r\ge6$. For a smooth metric family
$g_s=h+s\tau+O(s^2)$ there are representatives in a $G$-invariant Ebin
slice, with equivariant normal coordinate $\xi_s\in\nu_h$, satisfying
\[
                    \xi_s=sP\tau+O(s^2)
                       \quad\text{in }H^{r-1}(h).
\]
The estimate is uniform for smooth compact auxiliary parameter families.
Two such sufficiently near slice representatives are isometric only
when their normal coordinates differ by an element of $G$.
\end{lemma}
\begin{proof}
Use the smooth normal tube over the orbit $\mathcal O_h$ in
$H^r$ supplied by Ebin's construction. Let its inverse at $g_s$ be
$(a_s,v_s)$ with $a_s\in\mathcal O_h$ and $v_s\in\nu_{a_s}$.
The differential of the normal exponential map at $(h,0)$ adds its
tangent and normal arguments. Consequently
\[
 a_s=h+s(I-P)\tau+O(s^2),\qquad
 v_s=sP\tau+O(s^2)\quad\text{in }H^r.
\]
The smooth local orbit section gives $a_s=\eta_s^*h$ with
$\eta_s=\mathrm{id}+O(s)$ in $H^{r+1}$. Equivariance of the metric-space
exponential gives the slice coordinate
$\xi_s=(\eta_s^{-1})^*v_s\in\nu_h$.

We do not need smoothness of the full pullback action at equal Sobolev
orders. In local charts the product and composition estimates give,
for $\eta$ in a fixed small $H^{r+1}$ neighborhood of the identity,
\[
 \|\eta^*v-v\|_{H^{r-1}}
       \le C\|\eta-\mathrm{id}\|_{H^{r+1}}\|v\|_{H^r}.
\]
This follows by the mean-value formula in the coordinate argument of
$v$ and the Sobolev product estimate for the Jacobian factors. One
spatial derivative of $v$ is used. Pullback by $\eta^{-1}$ is uniformly
bounded at this lower order. Hence
\[
 \|(\eta_s^{-1})^*v_s-v_s\|_{H^{r-1}}=O(s^2),
\]
which proves the expansion. Smoothness of the tube inverse and the orbit
section makes all bounds uniform on compact auxiliary parameter sets.

Finally the slice intersection property says that an isometry between
two points in this slice belongs to $G$. The metric-space exponential
at $h$ is injective in the chosen neighborhood and is $G$-equivariant,
so the same statement holds exactly for $\xi$. No parameter regularity
of the isometries being compared is assumed.
\end{proof}

\subsection{The integral}
Let $d\mu$ be the Riemannian density induced on $\mathcal Z$ by the
$h$-Sasaki metric of $\Gr_2(TM)$. This choice is intrinsic to $h$,
so every background isometry preserves it. Normal reduction defines
a smooth function $\mathcal A_{2,\zeta}$ on $\mathcal Z$ independently
of the particular normal complement, as explained in
Proposition~\ref{prop:transverse}. Define
\begin{equation}\label{eq:profile-invariant}
 \mathfrak J(\zeta)=\int_{\mathcal Z}\mathcal A_{2,\zeta}^2\,d\mu.
\end{equation}
This quantity belongs to a deformation based at $h$. We do not
claim that it is defined by an isolated finite metric without its
limiting deformation data.

The profile enters the reduced coefficient in only one mixed term.
The partial antipodal map reverses that term and preserves the rest,
which removes the cross term in its square integral.

\begin{lemma}\label{lem:profile-gap}
The function $\mathfrak J$ is strictly decreasing on $[0,1]$.
\end{lemma}
\begin{proof}
The complete second identities give
\[
 \mathcal A_{2,\zeta}=J_0+12E_\zeta(c)n_xn_y,
 \qquad
 J_0=12P(c)\rho+\frac3{16}V_{dd}^{(2)}.
\]
Here $J_0$ is independent of $\zeta$ and $V_{dd}^{(2)}$ is the
$(K_n,-J_n)$ pure even coefficient before multiplying by $v^2$.
The map $\alpha(p,r)=(-p,r)$ is an isometry of $h$ and acts on
$\mathcal Z$ by $(p,r,[n])\mapsto(-p,r,[n])$.
It sends $c$ to $-c$ and preserves $\rho,n_xn_y,d\mu$.
The function $P$ is even. The tensors $D_1=K_X^\flat\odot J_Z^\flat$
and $D_2=|J_X|_h^2(J_Z^\flat)^2/12$ are preserved by $\alpha$.
Naturality of reduction therefore makes $V_{dd}^{(2)}$, and hence
$J_0$, even under $\alpha$. Each $E_\zeta$ is odd in $c$. Consequently
\[
 \mathfrak J(\zeta)=\int J_0^2\,d\mu
                   +144\int E_\zeta(c)^2n_x^2n_y^2\,d\mu.
\]
For $0<|c|<1$,
\[
 0<\frac{E_1(c)}{E_0(c)}
       =\frac{1600c^2}{516c^2+17344}\le\frac{80}{893}<1.
\]
Thus $E_\zeta(c)^2$ strictly decreases with $\zeta$ at those points.
The set where also $n_xn_y\ne0$ is a nonempty open subset of
$\mathcal Z$, of positive density measure. Strict decrease survives
integration. As an exact endpoint check,
\[
 E_0^2-E_1^2=
 \frac{c^2(1-c^2)^2(17344-1084c^2)(17344+2116c^2)}
      {5184(16-c^2)^2}.
\]
Both last factors are positive on $[-1,1]$. The accompanying
\path{verification/profile_separation_certificate.py} checks these
identities and the interpolation bound exactly.
\end{proof}

We next explain the invariance needed for finite metrics. It is
essential to allow varying isometries and different parameters,
without assuming a differentiable path of isometries.

\begin{lemma}\label{lem:reduced-second-naturality}
Let $m_s$ be a smooth metric deformation of $h$ whose first curvature
coefficient vanishes on $\mathcal Z$, and let $U_m(s,z)$ be its
fixed-$h$ normalized normal minimum. If smooth diffeomorphisms
$\psi_s$ satisfy $\psi_s=\mathrm{id}+O(s)$ in a sufficiently high
$C^k$ norm, with no differentiability in $s$ assumed, then
\[
 U_{\psi_s^*m_s}(s,z)=s^2\mathcal A_{2,m}(z)+O(s^3)
\]
uniformly on $\mathcal Z$. A background isometry $A$ instead
replaces the leading coefficient by $A^*\mathcal A_{2,m}$.
Multiplication by a spatially constant factor $1+O(s)$ leaves
the leading coefficient unchanged.
\end{lemma}
\begin{proof}
Use an equivariant normal tubular chart constructed from the
$h$-Sasaki metric. The lift of $\psi_s$ to the Grassmann bundle is
$\mathrm{id}+O(s)$, with its needed spatial derivatives. In the chart
it sends a normal minimum $w=O(s)$ to a point with base
$z'=z+O(s)$ and normal coordinate shifted by $O(s)$.
The derivative of $z'$ in a fibre direction is $O(s)$.
All these statements are uniform for the bounded quotients
$(\psi_s-\mathrm{id})/s$ in local charts.

For the scalar curvature numerator one has exactly
\[
 F_{\psi_s^*m_s}(s,y)=\omega_s(y)F_{m_s}(s,\psi_{s\#}y),
 \qquad \omega_s=1+O(s),
\]
where $\omega_s$ is the ratio of the two fixed-$h$ squared areas.
At $w=O(s)$, $F_{m_s}=O(s^2)$ and its base derivative is $O(s^2)$.
The stationarity equation for the new normal fibre thus gives an
old normal gradient $O(s^2)$, including the area-factor term.
Uniform invertibility of the normal Hessian places the image within
$O(s^2)$ of the old fibre minimum at $z'$. The value changes by
$O(s^4)$. Finally,
\[
 (1+O(s))U_m(s,z')=s^2\mathcal A_{2,m}(z)+O(s^3).
\]
This proves the first assertion without taking a parameter derivative
of $\psi_s$. An $h$-isometry preserves the equivariant tubular chart
and the area exactly, proving the second. For a constant rescaling,
the covariant curvature numerator is multiplied by that factor.
The same normal-minimum argument proves the last assertion.
\end{proof}

The following result allows the radial parameter on the second branch to range over a
given positive branch, including points outside the common interval
of Theorem~\ref{main}.
\begin{theorem}\label{thm:profile-separation}
Fix $\zeta\ne\xi$ in $[0,1]$ and a fixed positive branch
$g_{t,\xi}$, $0<t\le T$. There is $\eta>0$ such that, for
$0<s<\eta$, no $g_{s,\zeta}$ is isometric to a positive constant
multiple of any $g_{t,\xi}$ in that branch.
\end{theorem}
\begin{proof}
Normalize every metric to the volume of $h$ by
\[
 \mathfrak n(m)=\left(\frac{\operatorname{Vol}(h)}
                           {\operatorname{Vol}(m)}\right)^{1/2}m.
\]
In dimension four this removes any constant homothety. Both
normalized families tend to $h$ and have
$\min K_{\mathfrak n(g_{s,\zeta})}\sim s^3/192$.
Their reduced second coefficients remain $\mathcal A_{2,\zeta}$
by Lemma~\ref{lem:reduced-second-naturality}.

Suppose there are equivalences with $s_j\downarrow0$ and
$0<t_j\le T$. Positivity on every compact subinterval of the fixed
branch forces $t_j\to0$, since otherwise its volume-normalized minimum
curvature has a positive lower bound, whereas the new minimum tends
to zero. The parameter ratio can be fixed without using the cubic
minimum asymptotic. Both normalized families have the same odd
first tensor $k$. By Proposition~\ref{prop:infinitesimal},
$a=Pk\ne0$. The slice expansions and invariance of the odd norm give
\[
 s_j\|a\|+O(s_j^2)=t_j\|a\|+O(t_j^2).
\]
For small parameters, the two sides bound positive constant
multiples of $s_j$ and $t_j$, respectively. Hence their ratio is
bounded above and away from zero. Dividing by $s_j$ now gives
$t_j/s_j\to1$.

Apply the local slice construction of
Lemma~\ref{lem:differentiable-slice} at arbitrarily high fixed
Sobolev order to both smooth normalized families. Its gauges are
$\mathrm{id}+O(s_j)$ and $\mathrm{id}+O(t_j)$, hence have these
estimates in the required $C^k$ norm. Isometric slice
representatives differ by $A_j\in\operatorname{Iso}(h)$.
Consequently one can choose isometries between the normalized
metrics of the form a background isometry composed with a
$\mathrm{id}+O(s_j+t_j)$ gauge. No regularity of the original
isometries as a function of $j$ is needed.

Use Lemma~\ref{lem:reduced-second-naturality} for these gauges and
divide the normal minima by $s_j^2$. The ratio $t_j/s_j\to1$ gives
\[
 \|\mathcal A_{2,\zeta}-A_j^*\mathcal A_{2,\xi}\|_{C^0(\mathcal Z)}
                         \longrightarrow0.
\]
Every $A_j$ preserves $d\mu$. Taking square integrals yields
$\mathfrak J(\zeta)=\mathfrak J(\xi)$, contrary to
Lemma~\ref{lem:profile-gap}.
\end{proof}

\section{Homotheties between the deformed metrics}\label{uniform}
The preceding integral separates two fixed profiles. To obtain a
single interval for all the parameters we shall estimate the
difference of two tensors after orthogonal projection. The estimate
must also hold for differences supported on a single mode whose
order tends to infinity.

\subsection{An estimate for the second tensor}
For two profiles put
\[
 f=f_\zeta-f_\xi+\kappa(u_\lambda-u_\mu),\qquad
 d^2=|\zeta-\xi|^2+\kappa^2\sum_{j\ge1}m_j^{12}b_j^2
                                      |\lambda_j-\mu_j|^2 .
\]
All Sobolev estimates below can use the round product $q$ or $h$,
whose norms are equivalent. Write $\Delta$ for the union of the
two diagonals $p=\pm r$.

\begin{lemma}\label{coercive}
Uniformly for these differences and any smooth symmetric tensor $T$,
\[
 \|D(f)\|_{H^6}\le C d,\qquad
 d\le C\|P(D(f)+T)\|_{H^6}
 \quad\text{if } L_hT=0\text{ on every background flat plane}.
\]
\end{lemma}
\begin{proof}
For the upper bound, apply $(-\csc\delta\,\partial_\delta)^k$ to
$\sin^{12}\delta\cos(m\delta)$, $k\le6$. Each term is a bounded
trigonometric multiplier independent of $m$ times $m^i$ times
$\sin(m\delta)$ or $\cos(m\delta)$, $i\le k$. Indeed the smallest
possible power of $\sin\delta$ is $12-2k$. Orthogonality separately
in each sine or cosine sum on $[0,\pi]$ controls its $L^2$ norm by
the indicated weighted sequence norm. Product volume introduces
only the additional weight $\sin\delta\le1$. The chain rule for
the globally smooth $c$ and the smooth rotation forms gives the
first estimate.

Let $W=P(D(f)+T)$. At background flat planes $L_h$ annihilates
Lie derivatives because the background curvature has a minimum
there and curvature is natural. Thus $L_hW=L_hD(f)$.
One must control derivatives without restricting an arbitrary
Sobolev tensor to a smaller dimensional subset. Off $\Delta$ write
\[
 r=p\cos\delta+v\sin\delta,\quad |v|=1,\quad v\perp p,\quad n=p\times v.
\]
For fixed $(p,v)$ the curve is a $q$-geodesic and
$U=(v,0)$, $V=(0,\partial_\delta r)$ are $q$-parallel.
The fourth radial derivative of $L_h W$ is therefore a contraction of
$12\nabla_q^4 DR_h[W]$ along the curve. Its squared integral over
$M$ is bounded by $C\|W\|_{H^6}^2$. The product density is a constant
times $\sin\delta\,\dd\delta$ times Haar probability on $(p,v,n)$.
Using \eqref{linear}, the average of $n_1^2n_2^2$ equal to $1/15$
and $\sin^2\delta\le\sin\delta$ gives
\[
 \int_0^\pi\left|\sin\delta\,\partial_\delta^6 f(\cos\delta)\right|^2
       \dd\delta\le C\|W\|_{H^6}^2 .
\]
The multiplier for each mode $m_j$ has sine frequencies in
$[m_j-13,m_j+13]$. The highest coefficient is
$-(m_j+12)^6/2^{13}$. These bands are disjoint and avoid the
low modes. The coefficient of $\sin4\delta$ from $f_1-f_0$ is
$-2439/16$, since the coefficient of $\cos3\delta$ before
differentiation is $271/648$. Orthogonality gives the second
estimate. Termwise differentiation is justified by the uniform
decay. In particular the argument has no lower bound assumption
on a nonzero parameter difference.
\end{proof}

\subsection{An estimate for changes of coordinates}
Suppose smooth metrics $m_i,\widetilde m_i$ converge smoothly to $h$
and $m_i=a_i\Phi_i^*\widetilde m_i$, $a_i>0$. Volume gives $a_i\to1$.
After a subsequence $\Phi_i$ converges smoothly to an element of $G$.
Indeed both differentials and inverse differentials are bounded, and
the connection transformation formula bounds second and then higher
derivatives. Write
\[
 \Phi_i=A_i\circ e(V_i),\qquad A_i\in G,\qquad e(V)(x)=\exp^h_x V(x),
 \quad V_i\perp\ker(\Lie_{(\cdot)}h),\qquad V_i\longrightarrow0 .
\]
To obtain the factorization vary $A_i$ near the limiting isometry
and set the Killing projection of $\log^h_x(A_i^{-1}\Phi_i(x))$
equal to zero. The derivative in the group variable is minus the
identification with the Killing fields, so the implicit function
theorem applies. The orthogonality here is in $L^2(h)$.

Set $B_i=m_i-a_i A_i^*\widetilde m_i$. For future use,
\begin{equation}\label{gauge}
 \|V_i\|_{H^7}\le C\|B_i\|_{H^6},\qquad
 \|PB_i\|_{H^6}\le o(1)\|B_i\|_{H^6}.
\end{equation}
Indeed the Taylor expansion of $e(V)^*m$ in charts gives linear
term $\Lie_V m$ and a remainder bounded in $H^6$ by
$C\|V\|_{H^7}^2$ for $m$ bounded in $C^8$. This follows by
differentiating $m(e(V))\,\dd e(V)\,\dd e(V)$ twice in the path
parameter and using the Sobolev product estimate. Replacing $m$
in the linear term by $h$ costs $C\|m-h\|_{C^7}\|V\|_{H^7}$.
Consequently $B_i=a_i\Lie_{V_i}h+o(1)\|V_i\|_{H^7}$ in $H^6$.
The elliptic estimate and absorption give \eqref{gauge}. This
uses high derivatives of the individual metrics, never a higher
norm of a small profile difference.

\begin{proof}[Completion of the proof of Theorem~\ref{main}]
Suppose a sequence of equivalences violates the proposed parameter
or isometry classification, with $s,t\to0$ positive. Suppress
sequence indices and apply \eqref{gauge} with
$m=g(s,\zeta,\lambda)$, $\widetilde m=g(t,\xi,\mu)$.
Writing $A$ for the moving group element, we obtain
\[
 (1-a)h+sPH_1-at A^*PH_1=o(|1-a|+s+t).
\]
Divide by $|1-a|+s+t$ and pass to a subsequence. The odd projection
has nonzero fixed norm before multiplication by the radial parameters.
The two limiting radial fractions must coincide by equality of norms.
They cannot both vanish, since that would leave a nonzero multiple
of $h$. Thus $s/t\to1$. Pairing with $h$ gives $1-a=o(t)$ since
$A^*h=h$. The limit of $A$ fixes $PH_1$. By Lemma~\ref{stab} we may
compose the target with $F$, changing $\mu$ to $\iota\mu$ if necessary,
and suppose $A\to1$.

Now $A=\exp B$ in $G$ with $B$ a small Killing field. Use
\[
 \sigma=|1-a|+|s-t|+t|B|+t^2d.
\]
If $\sigma=0$, then $B_i$ of \eqref{gauge} is zero, hence so is
$V_i$, giving exactly an allowed equivalence. Otherwise
\begin{equation}\label{difference}
 B_i=(1-a)h+(s-t)H_1-t\Lie_BH_1+t^2D(f)+o(\sigma)
 \quad\text{in }H^6.
\end{equation}
The two second tensors differ by $D(f)$. The third tensor is affine in $\zeta$ and independent of
the added modes. Its difference costs $O(t^3|\zeta-\xi|)$.
Moving $A$ costs $O(t|B|^2+t^2|B|)$ beyond the term displayed,
by uniform smoothness of the individual tensors. All other product
errors are $O(t(|1-a|+|s-t|))$. Lemma~\ref{coercive} bounds
$\|B_i\|_{H^6}$ by $C\sigma$, hence $\|PB_i\|_{H^6}=o(\sigma)$.

The first three terms in \eqref{difference} have zero linearized
curvature on all the flat planes. For the third, differentiate the
same assertion for $A^*H_1$, $A\in G$. Apply Lemma~\ref{coercive} to $f$ with
$T=((1-a)h+(s-t)H_1-t\Lie_BH_1)/t^2$.
Boundedness of $P$ on the error gives $t^2d=o(\sigma)$. In the remaining projected odd equation,
$Pk$ and $\Lie_BPk$ are orthogonal because $G$ acts isometrically
on $L^2(h)$. Moreover $B\mapsto\Lie_BPk$ is injective, since its
kernel would fix two independent axes infinitesimally. It follows
that $|s-t|+t|B|=o(\sigma)$. The remaining scale term gives
$|1-a|=o(\sigma)$, a contradiction.

Thus every equivalence at sufficiently small positive parameters
is precisely the identity or the indicated $F$, including the
case of self-isometries. The map on the compact cone is continuous
by uniform convergence and injective by this result and positivity.
The target is Hausdorff, proving the embedding.
\end{proof}

\begin{proof}[Proof of Corollary~\ref{orientation}]
Fix $s,\zeta$ and choose a small radius sphere in the first $k+1$
even-indexed coordinates with every other added coordinate zero.
The quotient identifies just antipodal pairs, and every point on this
sphere has trivial isometry group. The map $F$ reverses orientation since on the first sphere $R$ has degree $-1$ and on the second $-R$
has degree $+1$. Over $\M_*$ the volume-normalized quotient by
orientation-preserving diffeomorphisms is a double cover, by the
slice theorem at metrics with trivial stabilizer \cite{Ebin,CK}.
The map from the sphere to this cover interchanges its sheets
under the antipodal map. It therefore identifies the pullback
cover with $S^k\to\RP^k$. The $k$th power of its degree-one class
is nonzero by the mod-two cohomology ring of real projective space.
The radius can be arbitrarily small. For the vertex first take $s$
small. In fact, for $k\ge2$ the map from $\pi_1(\RP^k)$ splits
the monodromy onto $\Z/2$ in the component containing the copy.
Here one works within the trivial-isometry locus throughout.
\end{proof}

\begin{remark}
Once a positive metric has full isometry group generated by an
orientation-reversing involution, the local projective links also
follow abstractly from the slice theorem. Indeed the space of smooth
anti-invariant functions is infinite dimensional by taking a ball
disjoint from its image and subtracting reflected functions.
Project $fg$ for such functions orthogonally off the Lie derivatives
at this metric $g$. The kernel consists of conformal factors of
conformal Killing fields, a finite-dimensional space by ellipticity
of the trace-free Killing operator composed with its adjoint in the
order $D^*D$. These variations have zero volume derivative. The
slice at $g$ therefore contains small anti-invariant tangent spheres
in every finite dimension. In equivariant slice coordinates these
give projective quotients, and positivity persists by openness.
The extra content of Theorem~\ref{main} is an explicit analytic
realization with the same first tensor, fixed third tensor at each
$\zeta$, a common threshold and a precise equivalence relation
all the way to a metric with zero planes.
\end{remark}

\section{Comparison with other constructions}\label{comparisons}
All comparisons use the formulas in the specified versions of the
preprints. No assumption on the regularity of a proposed family of
identifying diffeomorphisms is needed.

\paragraph{A comparison rule.}
Write a competing family as $h+T+o(\rho)$ in $H^6$, with smooth
convergence to $h$, $T=O(\rho)$, and $T/\rho$ ranging over a compact
set for $\rho>0$. If a sequence of homotheties exists as $s,\rho\to0$,
pull the metric \eqref{family} back to the competing side and divide
\eqref{gauge} by $s+\rho+|1-a|$. After passing to limits one gets
\begin{equation}\label{lim}
 \alpha A^*H_1-\beta T_0+\gamma h\in\mathcal K,\qquad
 \alpha,\beta\ge0,\qquad \alpha+\beta+|\gamma|=1,
\end{equation}
where $A\in G$ and $T_0$ is a limiting direction of $T/\rho$.
The sign of $\gamma$ absorbs the choice of scale convention.
If $\beta=0$, the odd part forces $\alpha=0$ and then $\gamma=0$,
a contradiction. Hence $\beta>0$. A nonzero test by $\ell$ on the
odd part of $T_0$ excludes \eqref{lim}. If the odd part vanishes,
then $\alpha=0$, and it suffices to exclude a multiple of $h$
modulo $\mathcal K$ for the remaining even direction. We do this
by averaging on closed $K_n,J_n$ geodesics. These averages kill
Lie derivatives. Cases with $\rho=0$ and competing metric $h$ are
immediate. This rule also gives uniform conclusions for compact sets
of auxiliary data with uniform remainders.

\subsection{The Brendle--Hung metrics}
Here and in the next subsection letters denoting the coefficients
of a competing metric are local to that comparison.
We compare any fixed smooth family
\begin{equation}\label{eq:new-family}
 g_s=h+s(k+u_0C+v_0D_1)+O(s^2),\qquad s\longrightarrow0,
\end{equation}
with smooth families
\begin{equation}\label{eq:BH-family}
 b_{t,\lambda}=h+t\{A(e_1)+B(e_2)+\lambda_cC+\lambda_dD_1\}
                  +O(t^2),\qquad\lambda\in\Lambda\subset\mathbb R^2.
\end{equation}
Here $\Lambda$ is compact and the remainders and their derivatives are
uniform in $\lambda$. Fixed Brendle--Hung second and third tensors, including
any fixed smooth extension of their torus correction, satisfy these
conditions. Uniformity over all unbounded choices of extensions or
couplings is not assumed. The exact nonscalar family in Theorem~\ref{thm:exact-main} has \eqref{eq:new-family} with $u_0=1,v_0=1/4$.

\begin{proposition}\label{thm:finite-nonisometry}
For sufficiently small $s>0$ and $|t|$, no metric in
\eqref{eq:new-family} or \eqref{family} is homothetic to any
$b_{t,\lambda}$ in \eqref{eq:BH-family}. The assertion is uniform
for compact smooth families with the stated estimates. The even
parts of the first variations can be replaced by arbitrary smooth
even tensors subject to the same bounds.
\end{proposition}
\begin{proof}
Take $\rho=|t|$. The argument leading to \eqref{lim} applies also
with $H_1$ replaced by the first variation in \eqref{eq:new-family}.
The odd part on our side is always $k$. The test by $\ell$ gives
zero on all its translates, while its value on the competing
direction is $\pm3/5$. This contradicts $\beta>0$.
\end{proof}

\begin{corollary}\label{cor:nonhomothety}
Suppose the branch $b_t$ is positive for $0<t\le T$. Then for
all sufficiently small $s>0$ the conclusion holds for the whole
branch. It also holds on a fixed negative branch of positive
curvature and uniformly for a compact smooth family of such
branches with a common interval.
\end{corollary}
\begin{proof}
For a four-dimensional metric define the volume normalization
\[
 \mathcal N(g)=\left(\frac{\operatorname{Vol}(h)}
                             {\operatorname{Vol}(g)}\right)^{1/2}g.
\]
It is smooth, commutes with diffeomorphisms, and satisfies
$\mathcal N(cg)=\mathcal N(g)$ for every constant $c>0$.
Its derivative at $h$ is
\[
 D\mathcal N_h(\tau)=\tau-
 \frac1{4\operatorname{Vol}(h)}
            \left(\int_M\operatorname{tr}_h\tau\,dV_h\right)h.
\]
On every closed parameter interval away from zero the minimum
sectional curvature of $\mathcal N(b_t)$ has a positive lower
bound. The corresponding minimum on our side tends uniformly to
zero. The proposition applies to the remaining interval.
\end{proof}

\subsection{The Fang--Wu metrics}\label{sec:fw}
We shall use the two closed geodesics on each background flat torus
obtained by turning the factors at the same speed, first in the same
direction and then in opposite directions. They distinguish the two
even tensors which occur in the comparison.

Let $V_x w=K_w(x)$ as in Lemma~\ref{lem:zeros}, and take its adjoint
with respect to the round product $q$. Write
\[
 A(x_1,x_2,x_3)=(x_3,0,x_1),\qquad
 L_\varepsilon=I+V_x(I+\varepsilon A)V_x^*,\qquad
 h_\varepsilon=\tfrac12 q(L_\varepsilon^{-1}\,\cdot,\cdot).
\]
Thus $h_0=h$ and $L_0^{-1}=C_x$ in the notation of
Lemma~\ref{lem:zeros}. By \cite[(1), (5) and Section 3]{FW}, for
$v=(\sqrt2,1,0)$ and $d=(2\sqrt2,-1,0)$ the family has the form
\begin{equation}\label{eq:fw-family}
 f_{\varepsilon,t}
 =h_\varepsilon+\varepsilon t\,U_\varepsilon
     +t^2(\varepsilon^2 W_\varepsilon-\lambda S_\varepsilon),
 \qquad S_\varepsilon=h_\varepsilon(J_d,\cdot)^2 .
\end{equation}
Here $U_\varepsilon,W_\varepsilon$ are the tensors denoted by
$h_v,k_v$ in \cite[(5)]{FW}, with duals taken for $h_\varepsilon$.
We use only their smooth dependence on $\varepsilon$.
The coefficient $\lambda>0$ is fixed. Put
\[
 B=\left.\frac{d}{d\varepsilon}\right|_0h_\varepsilon,\qquad
 S_0=h(J_d,\cdot)^2.
\]
Both tensors are even under $\mathcal A(p,r)=(-p,-r)$.
Indeed $K_w$ and $J_w$ are equivariant under $\mathcal A$ for each
constant $w$, and $q$ is invariant. Differentiating the inverse gives
\begin{equation}\label{eq:fw-derivative}
 B(X,X)=-\tfrac12\langle A V_x^*L_0^{-1}X,V_x^*L_0^{-1}X\rangle .
\end{equation}

For a closed affinely parametrized $h$-geodesic with velocity $X$,
the integral of $(\mathcal L_Yh)(X,X)$ over one period vanishes
for every vector field $Y$, since the integrand is
$2\,d(h(Y,X))/du$. This gives the following test for independence
in the quotient by changes of coordinates and scale.

\begin{lemma}\label{lem:fw-independent}
If $\alpha B+\beta S_0=\mathcal L_Yh+c h$ for constants
$\alpha,\beta,c$ and a smooth vector field $Y$, then
$\alpha=\beta=c=0$.
\end{lemma}
\begin{proof}
Fix a unit vector $n$ and the torus $T_n$ of Lemma~\ref{lem:zeros}.
On $T_n$ put $X=K_n$ and $Z'=J_n$. In the circle coordinates of
the two factors their components are $(1,1)$ and $(1,-1)$.
Since $T_n$ is totally geodesic with constant metric coefficients,
their integral curves are $2\pi$-periodic affinely parametrized
$h$-geodesics. We have
\[
 V_x^*X=2n,\quad L_0X=3X,\qquad
 V_x^*Z'=0,\quad L_0Z'=Z'.
\]
Using \eqref{eq:fw-derivative} and
$q(J_d,X)=0$, $q(J_d,Z')=2\langle d,n\rangle$, we obtain
\begin{equation}\label{eq:fw-periods}
\begin{array}{c|ccc}
 &h&B&S_0\\ \hline
 (X,X)&1/3&-2\langle An,n\rangle/9&0\\
 (Z',Z')&1&0&\langle d,n\rangle^2 .
\end{array}
\end{equation}
All entries are constant along the indicated curves.
Integrating the assumed identity and dividing by the period gives
\[
 -\tfrac29\alpha\langle An,n\rangle=c/3,\qquad
 \beta\langle d,n\rangle^2=c .
\]
For $n=(e_1+e_3)/\sqrt2$ and $(e_1-e_3)/\sqrt2$ the first
equation gives opposite left sides, so $\alpha=c=0$.
Taking $n=d/|d|$ in the second gives $\beta=0$.
\end{proof}

\begin{proposition}\label{thm:intro-fw}
For each fixed choice of the coefficient $\lambda>0$ in
\eqref{eq:fw-family} there is a $\delta>0$ such that no metric
in \eqref{family} with $0<s<\delta$ is homothetic to
$f_{\varepsilon,t}$ for $|\varepsilon|+t^2<\delta$.
\end{proposition}
\begin{proof}
Set $\rho=|\varepsilon|+t^2$. The leading part of
$f_{\varepsilon,t}-h$ is $\varepsilon B-\lambda t^2 S_0$,
with remainder $O(\rho^{3/2})$ in each fixed differentiability
norm. It is even. Thus $\alpha=0$ in \eqref{lim}. Any limiting
direction is $aB-\lambda bS_0$, with $|a|+b=1$ and $b\ge0$.
By Lemma~\ref{lem:fw-independent} it cannot be a multiple of $h$
modulo Lie derivatives. Indeed the three period tests in its proof,
in the columns $B,S_0,-h$, have matrix
\[
 \begin{pmatrix}-2/9&0&-1/3\\2/9&0&-1/3\\0&9&-1\end{pmatrix}.
\]
of determinant $-4/3$. This proves the assertion without imposing
a relation between $\varepsilon$ and $t$.
\end{proof}

\begin{remark}
The comparison can also be expressed by an invariant of the slice.
Let $\xi(g)$ be the normal coordinate of a slice representative of
$\mathcal N(g)$ and put $Q_h=P\,D\mathcal N_h$. For $\xi\ne0$ set
\[
 \mathfrak r(\xi)=\frac{\|\xi^\odd\|_{L^2(h)}}{\|\xi\|_{L^2(h)}} .
\]
Since the simultaneous antipode is central in $G$, the ratio is
independent of the choice of representative. By
Lemma~\ref{lem:differentiable-slice}, uniformly in $\zeta$,
\[
 \mathfrak r(\xi(g_{s,\zeta}))\longrightarrow
 \frac{\|Pk\|_{L^2(h)}}{\|Q_hH_1\|_{L^2(h)}}>0.
\]
On the other hand, $\mathfrak r(\xi(f_{\varepsilon,t}))=O(\sqrt\rho)$
for $\rho>0$. Indeed, put $a=\varepsilon/\rho$, $b=t^2/\rho$ and
apply the slice expansion after volume normalization to the path
\[
 h_{\sigma a}+\sigma a u\,U_{\sigma a}
 +\sigma b\{(\sigma a)^2W_{\sigma a}-\lambda S_{\sigma a}\}.
\]
Taking $\sigma=\rho$, $u=t$ gives
$\xi(f_{\varepsilon,t})=\rho Q_h(aB-\lambda bS_0)+O(\rho^{3/2})$.
The leading direction is even and its norm is bounded away from
zero by Lemma~\ref{lem:fw-independent} and compactness.
\end{remark}

\subsection{The Li--Petersen metrics}
In \cite[(2.3)--(2.5), (5.1)]{LP} rename their parameter $s$ as
$r_0$ and write $u=r_0\varepsilon$. The two expressions extend to
independent $(r_0,u)$ near zero. Put
\[
 \lambda_P=(1+p_3^2)(p_1\,\dd p_2-p_2\,\dd p_1),\quad
 L=6\{X_r^\flat\odot Y_{e_1+e_2}^\flat+
                    X_{e_1-e_2}^\flat\odot Y_p^\flat\}.
\]
Here the point of $M$ remains $(p,r)$. The leading tensors are
$r_0 L+u E_i$, with
\[
 E_1=(Y_{e_3}^\flat)^2+2\lambda_P\odot K_{e_1}^\flat,\qquad
 E_2=(K_{e_3}^\flat)^2/4+2\lambda_P\odot K_{e_1}^\flat .
\]
Indeed differentiation of the inverse cometric gives a minus sign
canceling the minus in (2.4), and the shear contributes both mixed
entries. The direct formula gives the second square instead.
The error is $O((|r_0|+|u|)^2)$. The odd tensor $L$ gives the
$L_x$ row by replacing $e_1$ by $w$ and deleting the $e_2$ terms.
The $E_i$ are even. Thus \eqref{lim} forces the limiting fraction
of $r_0$ to vanish. In either case the average of $E_i(K_n,K_n)$ is
\[
 \frac{n_3^2}{36}+\frac{n_1n_3(3-n_3^2)}3 .
\]
In fact $h(Y_{e_3},K_n)=n_3/6$, $h(K_{e_i},K_n)=n_i/3$,
and the mean of $p_3^2$ is $(1-n_3^2)/2$. The display is not
constant whereas $h(K_n,K_n)=1/3$. This excludes the remaining
direction. Separation holds for all sufficiently small $s>0$ and
$|r_0|+|u|$, including both positive paths of \cite{LP}.

\subsection{Changing the Cheeger parameter}
Let $h_t=\tfrac12g_{\mathrm{CM},t}$, so $h_1=h$.
For $t>0$ the locus with more than one zero plane is
$\Delta_+\cup\Delta_-$, $\Delta_\pm=\{(p,\pm p)\}$,
by the zero set description in \cite[Part II, Section 3]{BQ}
or \cite[Section 3]{CGS}. Both components are round of radius
$(1+2t)^{-1/2}$, and their mutual distance is $\pi/2$.
Indeed, with $Vw=K_w$, one has
$h_t=\tfrac12q((I+tVV^*)^{-1}\cdot,\cdot)$, using the round adjoint.
On the regular set $\delta=\arccos(p\cdot r)$ is invariant under
diagonal rotations and $|\dd\delta|_{h_t}=2$. This gives the lower
bound by integrating between regular level sets. Opposite unit
rotations of $p,r$ from a common starting point give a unit-speed
$J_n$ path attaining it. The scale-invariant ratio
\[
 \frac{\operatorname{area}_{h_t}(\Delta_+)}
      {\operatorname{dist}_{h_t}(\Delta_+,\Delta_-)^2}
 =\frac{16}{\pi(1+2t)}
\]
therefore distinguishes different positive $t$. At $t=0$ the product
has multiple zero planes at every point. Consequently every fixed
distinct background and every family sufficiently close to it
is separated from our cone near its vertex by the Hausdorff property.
This applies uniformly to compact sets of distinct backgrounds.

For comparisons near $t=1$, the even tensor $\dot h_1$ cannot
be a gauge plus a multiple of $h$. Its periods on $K_n,J_n$ are
$-2/9,0$ by differentiating their squared lengths $1/(1+2t),1$.

\subsection{The Burago--Qiu sequence and the tensors at parameter one}
The sequence in \cite[Theorem II.1.1 and Lemma II.1.2]{BQ} converges
after a constant normalization to the round product. The preceding
argument separates its entire tail. For any fixed sequence of
strictly positive metrics so obtained, the finitely many initial
classes are distinct from $[h]$ by positivity. Shrinking the common
interval for $s$ therefore excludes the whole sequence. This reasoning
does not require uniform estimates on their auxiliary corrections.

There is a separate comparison at the common background. In
\cite[Part II, Section 4]{BQ} the first polar tensor at $t=1$ is
\[
 A_Q(w)=\tfrac12(c-3)K_{p+r}^\flat\odot K_w^\flat
             +\tfrac32(1-c)K_{r-p}^\flat\odot J_w^\flat.
\]
Its mirror $B_Q$ uses the first partial antipode. Use
$\rho=|t-1|+|v|$ for a perturbation amplitude $v$. The comparison
applies to the tensor germ with expansion
\[
 h+(t-1)\dot h_1+
 v\{A_Q(e_1)+B_Q(e_2)+\lambda_c C+\lambda_d D_1\}+o(\rho)
\]
under the convergence hypotheses of the comparison rule, with bounded
couplings and uniform error. The $e_1$ test on the odd term is
$-3/4$. Thus the $v$ fraction must vanish, leaving the impossible
$\dot h_1$ direction. This comparison of formulas makes no assertion
about their positivity near $t=1$.

\subsection{Cavenaghi--Georgiev--Speran\c ca}
For every fixed $N$ in \cite[Section 7.3]{CGS}, $t_N=1+\sqrt2/N$
differs from one. The preceding distance argument suffices for each
such germ. We now prove a stronger conclusion. There exist $N_0,v_0,s_1>0$ giving separation
from \eqref{family} for
\[
 N\ge N_0,\quad |c_0|,|d_0|\le1,\quad |v|<v_0,\quad 0<s\le s_1.
\]
Here $v$ is the actual amplitude in their Section 4.1 and $c_0,d_0$
are their couplings $c,d$. We reserve $c$ for $p\cdot r$. Use $A=B=1$ and the prescribed
extensions of Propositions 6.4 and 7.2. The assertion applies when
their metric is defined and positive definite. It does not require
a uniform interval of positive sectional curvature for their family.

\paragraph{The cutoff functions.}
Retain their functions $f_{aa},f_{bb},f_{ab}$ in (21), but put
$\phi_{ad}=\phi_{bd}=\chi=0$ in Definition 1 and perform the same
metric completion (3). Call the resulting metric $\widehat g$.
The three omitted functions are extensions by the operator in
Lemma 11 of \cite{CGS}. Each vanishes on a nonempty open cap near
$p=e_3$ because of the factor cutting off near $p_1^2+p_2^2=0$
in our coordinates. The actual metric thus agrees with $\widehat g$
on a nonempty open set, even if the cap shrinks with $N$.

The truncated family is real analytic in space and smooth in its
parameters near $t=1,v=0$. Here are details since smoothness alone
would not justify the next step. In computing $F_{ij}$ of (17)
all correction functions and $c_0,d_0$ are initially zero. The
metric entries are analytic by the algebraic block completion.
The reduced second coefficient is the Schur complement of the
normal Hessian on an analytic transversal. Such transversals exist
at all phases by the analytic incidence parametrization of the flat
locus and the nonsingularity of its normal Hessian
\cite[Proposition 3.3 and Section 5]{CGS}. Equivalently the Hessian
at $t=1$ is the one used in Lemma~\ref{lem:background}, and nonsingularity
persists uniformly for $t$ near one. Fix a normal with $n_1 n_2\ne0$,
vary the phase analytically, and polarize (17) in $A,B$.
This gives analytic $F_{ij}(t,\delta)$, including the two exceptional
phases by continuity. Integrating (21) twice with the periodic
zero-mean conditions preserves analyticity. Evenness and periodicity
give even Taylor series at $0,\pi$, hence analytic functions of
$\cos\delta$ through both endpoints. Formula (3) now gives the
assertion about $\widehat g$, which is globally positive definite
for small $|v|$ uniformly in the bounded parameters.

If the actual metric were homothetic to \eqref{family}, the latter
would therefore be locally homothetic to $\widehat g$ on an open set.
Such a germ extends globally for these analytic metrics. Indeed
absorb the constant into one metric. On normal balls of a common
radius below the two injectivity radii, the formula
$\exp_y\circ d\Phi_x\circ\exp_x^{-1}$ extends an isometry germ at $x$.
The metric identity continues on the ball by real analyticity.
One can continue along every path by compactness, and uniqueness
and simple connectivity give path independence by monodromy.
The global local isometry is a covering by compactness, hence a
diffeomorphism since the target is simply connected. This step
requires analyticity of the two compared analytic metrics only.
No uniform control of the removed small-divisor terms is used.

\paragraph{The truncated first variation.}
By \cite[Definition 1 and (12)]{CGS}, writing $V_w=Y_w$,
the first coefficient at $t=1$ is
$a(e_1)+b'(e_2)+c_0 C+d_0 K_X^\flat\odot V_Z^\flat$, with
\begin{align*}
 a(w)&=V_{p+r}^\flat\odot(3K_w^\flat+\tfrac{69}{20}J_w^\flat),\\
 b'(w)&=5(K_{p+r}^\flat+K_{r-p}^\flat)\odot V_w^\flat
              -cV_{p+r}^\flat\odot(\tfrac74K_w^\flat+\tfrac{11}4 J_w^\flat).
\end{align*}
The first two terms are odd and the last two even. With
$\rho=|t_N-1|+|v|$, the first-order change is
$(t_N-1)\dot h_1$ plus $v$ times this coefficient, with a uniform
$O(\rho^2)$ remainder for the truncated metric. The test of $a$
equals $213/320$, and the $e_2$ term drops out of the Haar projection.
Equation \eqref{lim} first forces the fraction of $v$ to vanish,
then excludes the remaining $\dot h_1$ direction. This proves the
claimed uniform separation and completes Theorem~\ref{sep}.

\section{Verification of the curvature identities}
\label{sec:verification}

The independent coordinate certificates in
Appendix~\ref{sec:independent-coordinate} reconstruct the full
second-order algebra in $\mathbb Q(t)$, all critical cubic modes,
and the complete diagonal Hessians. Their source files share no
redundant curvature or original metric-input implementation.
The default reproduction mode checks exact algebra and sealed recorded
results. \texttt{--full} rebuilds both curvature implementations.
The option \texttt{--independent} rebuilds the coordinate certificates
without rerunning the redundant computation.

The profile-interval certificate requires equality of all seven
endpoint source functions. This equality, and existence of the
linear endpoint input, are mandatory assertions in the reproduction
entry point. A missing input or a changed mode causes failure.
Independent Sturm-sequence checks also certify both endpoint
quadratic lower bounds on the whole closed interval.

For the background, the six-field computation reconstructs the
fixed-base plane Hessian. The zero-plane derivative then gives the
trace and product of the four full normal eigenvalues, including their
positive diagonal limits. The programs are
\path{verification/check_mixed_terms.py} and
\path{verification/check_background.py}.
The geometric embedding and continuity arguments are in
Lemma~\ref{lem:background}. A finite grid is not used for extension.

The inverse-design input supplies only generic scalar two-jet
arithmetic. From the cometric and six rotation fields,
\path{verification/derive_profile.py}
derives the background Hessian, six first-tensor gradients and their
complete quadratic response. It then solves for the second repair.
The companion profile program solves the cubic coefficient conditions
and proves the bound in Lemma~\ref{lem:second}. The first two spatial
derivatives belong to the resulting global polynomial.

The full mixed/even calculation verifies 171 identities by exact axis
polarization, comprising 90 odd--even repairs, 15 CC conditions, 36 DD conditions
and 30 CD conditions. All coefficients are rational functions of the
relative angle. The interpolation ranks are checked exactly, so these
checks reconstruct the entire axis polynomials. Tangential restrictions
of the global second repairs suffice for their flat-torus linear
response. Full spatial derivatives are retained for first-plane motion.
A contraction using the vanishing background tangential connection
covectors reduces the first-gradient calculation. Its four graph
entries are compared with the complete formula on a basis tensor.

The actual cubic-profile source is rebuilt by
\path{verification/rebuild_cubic_source.py}
using the redundant formula and the solved coefficients. Independently,
\path{verification/compare_cubic_source_coordinate.py} builds the same
metric jets and uses the coordinate connection and curvature formula.
All coefficients through order three agree identically on the entire
critical torus. The source modes are represented in
$\mathbb Q(i)(\tan(\theta/2))[e^{i\phi},e^{-i\phi}]$.
The separate critical-stationarity program checks all four graph
directions. The finite correction program solves its four rational
frequency equations and the mean equation, then checks all seven
corrected residuals. Affine dependence on the second repair extends
these critical identities to the full profile interval.

The linear endpoint bound is rechecked by
\path{verification/linear_profile_bound.py}. The five exact Bernstein
intervals cover the whole closed interval. The coefficient gap behind
profile separation is checked by
\path{verification/profile_separation_certificate.py}.
The nonisometry argument additionally requires the written naturality,
parameter matching and slice proofs of
Section~\ref{sec:profile-separation}. The polynomial gap alone is not
a finite-isometry proof.

\path{verification/independent_first_order_witness.py}
rebuilds the five-entry table in Proposition~\ref{prop:infinitesimal}
from the affine tensor, the Brendle--Hung musical formulas and the
Lie derivative. Its Haar projection interpretation is proved in the
text. For the Fang--Wu comparison,
\path{verification/closed_geodesics.py} checks the contractions in
\eqref{eq:fw-periods} and the independence of the three period
tests. The computations in
\path{verification/check_identities.py} give the additional rows
of the table, the Li--Petersen averages and the action of $F$ on the polynomial blocks.
The Hessian in Appendix~\ref{auditH}, the polynomial estimates of
Lemma~\ref{lem:profile-uniform} and the symbolic frequency bounds
of Lemma~\ref{coercive} are checked in \path{verification/independent_checks.py}.
The passage to actual homotheties in Sections~\ref{uniform}
and~\ref{comparisons} and the assertion about the orientation
cover are geometric arguments.

\appendix
\section{Curvature in a finite redundant frame}
\label{sec:frame}
The sphere factors have natural global rotation fields, but these
fields are linearly dependent. Selecting four of them would
introduce singular choices, while keeping all six gives a uniform
description. Moving Parseval frames provide the appropriate
bundle language \cite{FPWW}. We use the redundant-frame curvature
method employed in our eleven-sphere work \cite{DHZ11}. For
independence, we derive all formulas here from Koszul and the
definition of curvature on the tangent quotient. No curvature
conclusion of that paper is needed in the argument below.

Fix a smooth auxiliary metric $q$ on a compact manifold $M$. Let
$S:M\times\mathbb R^N\to TM$ be a smooth surjective bundle map satisfying
$SS^{*q}=I_{TM}$. Write $X_i=Se_i$, $\theta=S^{*q}$,
$\Pi=S^{*q}S$ and $N_0=I-\Pi$. Such a family is a moving Parseval
frame. This notion and its existence are established in \cite{FPWW}.
The fields need not be linearly independent or Killing.

\begin{proposition}[Metric and connection on the tangent quotient]
\label{prop:frame}
For a smooth symmetric matrix function $F$, set
$g(V,W)=(\theta V)^TF(\theta W)$ and $G=\Pi F\Pi$.
Then $g$ is positive definite exactly when $G+N_0$ is positive definite.
In that case
\[
 G^\dagger=(G+N_0)^{-1}-N_0.
\]
Choose smooth coefficients $c_{ij}^a$ such that
$[X_i,X_j]=c_{ij}^aX_a$, and write $D_i=X_i$ on scalar entries. Put
\begin{align*}
 b_{ij,k}&=\tfrac12(D_iG_{jk}+D_jG_{ik}-D_kG_{ij}
 +c_{ij}^aG_{ak}-c_{jk}^aG_{ai}+c_{ki}^aG_{aj}),\\
 \Gamma_{ij}^a&=(G^\dagger)^{ak}b_{ij,k},\\
 r_{ijk}^a&=c_{ij}^b\Gamma_{bk}^a-D_i\Gamma_{jk}^a
 +D_j\Gamma_{ik}^a-\Gamma_{jk}^b\Gamma_{ib}^a
 +\Gamma_{ik}^b\Gamma_{jb}^a.
\end{align*}
With $R(X,Y)Z=\nabla_{[X,Y]}Z-\nabla_X\nabla_YZ+
\nabla_Y\nabla_XZ$, the curvature components are
$R_{ijkl}=g(R(X_i,X_j)X_k,X_l)=G_{al}r_{ijk}^a$.
This convention gives positive $R(X,Y,X,Y)$ on a round sphere.
\end{proposition}
\begin{proof}
We first identify the two parts of the coefficient space. The
Parseval identity gives $\Pi^2=\Pi=\Pi^T$, $S\Pi=S$, and
\[
 \mathbb R^N=\operatorname{im}\Pi\oplus\ker S,
 \qquad \ker S=\operatorname{im}N_0.
\]
The restriction of $S$ to $\operatorname{im}\Pi$ is an isometry
onto $(TM,q)$, with inverse $\theta$. Since $\theta S=\Pi$,
the actual Gram matrix is
$g(X_i,X_j)=(\Pi F\Pi)_{ij}=G_{ij}$.
On $\operatorname{im}\Pi$, $G$ represents $g$, while on
$\ker S$ it vanishes. Thus $A=G+N_0$ has the block form
$G|_{\operatorname{im}\Pi}\oplus I_{\ker S}$.
This proves the positivity assertion and gives
$A^{-1}=G^\dagger+N_0$. In particular,
\begin{equation}\label{eq:quotient-inverse-identities}
 GG^\dagger=G^\dagger G=\Pi,\qquad
 GG^\dagger G=G,\qquad G^\dagger N_0=0.
\end{equation}
These identities hold smoothly in the base point since $A$ is a
smooth positive matrix of full rank. No fixed kernel is assumed.

Next apply Koszul's identity to the actual vector fields
$X_i,X_j,X_k$. Since $G_{ij}=g(X_i,X_j)$, it reads
\begin{align*}
 2g(\nabla_{X_i}X_j,X_k)={}&D_iG_{jk}+D_jG_{ik}-D_kG_{ij}\\
 &+c_{ij}^aG_{ak}-c_{jk}^aG_{ai}+c_{ki}^aG_{aj}.
\end{align*}
This is exactly $2b_{ij,k}$. At each point $b_{ij,\cdot}$
annihilates $\ker S$, because it pairs a tangent vector with
$S$ of the coefficient argument. Hence it belongs to
$\operatorname{im}\Pi$. The identities
\eqref{eq:quotient-inverse-identities} imply
$G\Gamma_{ij}=b_{ij,\cdot}$. Therefore
\[
 g(S\Gamma_{ij},X_k)=b_{ij,k}
                    =g(\nabla_{X_i}X_j,X_k)
\]
for every $k$. Surjectivity of $S$ and nondegeneracy of $g$ give
$S\Gamma_{ij}=\nabla_{X_i}X_j$. This is how the generalized
inverse replaces the ordinary inverse of a basis Gram matrix.
More generally, covectors $a,d$ annihilating $\ker S$ satisfy
\begin{equation}\label{eq:quotient-covector-pairing}
 g(SG^\dagger a,SG^\dagger d)=a^TG^\dagger d.
\end{equation}

Finally, differentiate the vector-field identity, retaining its
variable coefficients, to obtain
\[
 \nabla_{X_i}(\nabla_{X_j}X_k)
   =S\bigl(D_i\Gamma_{jk}^a
                 +\Gamma_{jk}^b\Gamma_{ib}^a\bigr)_{a=1}^N.
\]
Also
$\nabla_{[X_i,X_j]}X_k=S(c_{ij}^b\Gamma_{bk}^a)_{a=1}^N$.
Substitution in the stated curvature convention gives $Sr_{ijk}$.
Pairing with $X_l$ gives $G_{al}r_{ijk}^a$.
All identities were obtained from the actual metric and vector
fields. Thus changing a bracket representative by a smooth
kernel-valued coefficient vector changes none of the resulting
tangent vectors or curvature components. In particular, the
calculation is valid across points where a chosen independent
subfamily of the $X_i$ ceases to be a basis.
\end{proof}

The matrix $F$ is a coefficient matrix, whereas $G$ is the actual Gram
matrix. A change $F\mapsto F+E$ with $\Pi E\Pi\equiv0$ changes neither
the metric nor its curvature. This is an identity of smooth tensor
fields, not a permission to vary their spatial jets independently.

For implementation let $A=G+N_0$. Ordered derivatives satisfy
\begin{align*}
 D_iG^\dagger={}&-A^{-1}(D_iA)A^{-1}-D_iN_0,\\
 D_iD_jG^\dagger={}&A^{-1}(D_iA)A^{-1}(D_jA)A^{-1}
 +A^{-1}(D_jA)A^{-1}(D_iA)A^{-1}\\
 &-A^{-1}(D_iD_jA)A^{-1}-D_iD_jN_0.
\end{align*}
In particular the kernel projector cannot be frozen. If the structure
coefficients vary, $D_i c_{jk}^a$ is included when differentiating
$\Gamma$. In coordinates,
\[
 D_iD_jF=X_i^aX_j^b\partial_a\partial_bF
       +X_i^a(\partial_aX_j^b)\partial_bF.
\]
These derivatives are generally not symmetric. The formula for curvature
uses actual spatial two-jets. Verifying the geometric hypotheses of the
next theorem, such as the Hessian of curvature, can require higher
spatial derivatives. No reduction to freely prescribed metric two-jets
is asserted.

\begin{proposition}[Products of spheres]
\label{prop:spheres}
On $S^n\subset\mathbb R^{n+1}$, the $n(n+1)/2$ fields
$X_{ij}(x)=x_i e_j-x_j e_i$ ($i<j$) form a Parseval frame for the
round metric. Their Gram projector has polynomial entries
\[
 \Pi_{ij,kl}=x_ix_k\delta_{jl}-x_ix_l\delta_{jk}
             -x_jx_k\delta_{il}+x_jx_l\delta_{ik}.
\]
Taking the direct sum on a product of spheres gives a global polynomial
projector of constant rank. Proposition~\ref{prop:frame} then applies
to every smooth metric on that product, regardless of its symmetries.
\end{proposition}
\begin{proof}
Expanding the sum gives
$\sum_{i<j}X_{ij}X_{ij}^T=I-xx^T$, which is the identity on the
tangent space. Taking pairwise inner products gives the displayed
projector. The factors of a product are orthogonal for its auxiliary
round product metric, so the projector is block diagonal.
\end{proof}

This transfers the curvature representation, not the positivity
hypotheses. For example, a background on another product can have a
different or nonsmooth zero set and fail the next criterion.

\subsection{Contracting the redundant formula before computing curvature}
\label{sec:contracted-redundant}

We now contract the redundant-frame formula just derived. This is
the curvature method employed in our eleven-sphere work
\cite{DHZ11}. The derivation here is independent of the curvature
results of that paper. On $S^2\times S^2$ the six global rotation
fields span the four-dimensional tangent space, so the calculation
takes place on the tangent quotient. Keeping all six avoids a
singular choice of an independent subfamily. The Gram formula
also allows us to reduce the amount of algebra.
Usually we need a curvature numerator on a selected plane rather than
all components of the curvature tensor. In that situation we can
contract Koszul first. Metric compatibility then cancels the spatial
derivatives of the pseudoinverse. The moving kernel is still present
in the derivatives of the Gram matrix. It has not been frozen.

We keep the Parseval synthesis map $S$ and the Gram matrix $G$ of
Proposition~\ref{prop:frame}. Suppose the frame brackets have constant
representatives $c_{ij}^k$, as for the six rotations on $S^2\times S^2$.
For coefficient vectors $x,y\in\mathbb R^N$ write
$D_xf=(Sx)f$ for differentiation along $Sx$ and
$[x,y]_c^k=c_{ij}^kx^iy^j$. Coefficients in these expressions are
held spatially constant. At any chosen point they can represent any
tangent two-plane, despite the redundancy.
Here $D_x$ differentiates the scalar Gram entries. For example,
$D_xG(y,z)$ means $(Sx)(y^TGz)$ with $y,z$ held constant.
These are ordinary directional derivatives of scalar functions.
The explicit bracket terms below retain the noncommutativity
of the rotation fields.

The symmetric lower connection covector is sufficient for the
quadratic terms. For a constant coefficient vector $z$, put
\begin{align*}
 2B_G(x,y)(z)={}&D_xG(y,z)+D_yG(x,z)-D_zG(x,y)\\
 &-G([y,z]_c,x)+G([z,x]_c,y).
\end{align*}
Thus $B_G(x,y)=(b(x,y)+b(y,x))/2$, where $b$ is the lower
connection in Proposition~\ref{prop:frame}. Each of these covectors
annihilates the kernel of $S$. This fact makes the following inverse
pairings intrinsic to the tangent quotient.

\begin{proposition}\label{prop:contracted-redundant}
Set $w=[x,y]_c$ and write $G(u,v)=u^TGv$. Then
\begin{align*}
 R_g(Sx,Sy,Sx,Sy)={}&
 \tfrac12(D_xD_y+D_yD_x)G(x,y)\\
 &-\tfrac12D_x^2G(y,y)-\tfrac12D_y^2G(x,x)\\
 &+\tfrac32\{D_xG(w,y)-D_yG(w,x)\}\\
 &+\tfrac12G([w,x]_c,y)+\tfrac12G([y,w]_c,x)
                                      -\tfrac34G(w,w)\\
 &+B_G(x,y)^TG^\dagger B_G(x,y)
                  -B_G(x,x)^TG^\dagger B_G(y,y).
\end{align*}
Only the value of $G^\dagger$, together with the actual ordered
first and second frame derivatives of $G$, is required.
If $[x,y]_c=0$, the three explicit bracket contributions vanish.
\end{proposition}
\begin{proof}
We give the contraction explicitly, so no formula from
\cite{DHZ11} has to be imported. Write
$b(x,y)(z)=g(\nabla_{Sx}Sy,Sz)$, as supplied by Koszul in
Proposition~\ref{prop:frame}. If covectors $a,d$ annihilate
$\ker S$, their corresponding tangent vectors have inner product
$a^TG^\dagger d$. For $X=Sx$, $Y=Sy$, metric compatibility gives
\begin{align*}
 g(\nabla_X\nabla_YX,Y)
  &=D_x\{b(y,x)(y)\}-b(y,x)^TG^\dagger b(x,y),\\
 g(\nabla_Y\nabla_XX,Y)
  &=D_y\{b(x,x)(y)\}-b(x,x)^TG^\dagger b(y,y).
\end{align*}
Subtract the first identity from the second and add
$g(\nabla_{[X,Y]}X,Y)=b(w,x)(y)$. With our curvature
convention this gives
\begin{align*}
 R_g(X,Y,X,Y)={}&b(w,x)(y)-D_xb(y,x)(y)+D_yb(x,x)(y)\\
 &+b(y,x)^TG^\dagger b(x,y)
                         -b(x,x)^TG^\dagger b(y,y).
\end{align*}
Koszul gives
$b(y,x)(y)=\tfrac12D_xG(y,y)-G(w,y)$ and
$b(x,x)(y)=D_xG(x,y)-\tfrac12D_yG(x,x)-G(w,x)$.
Since the bracket representatives are constant, $w$ is constant
as well. A second application of Koszul gives
\begin{align*}
 2b(w,x)(y)={}&D_wG(x,y)+D_xG(w,y)-D_yG(w,x)\\
 &+G([w,x]_c,y)+G([y,w]_c,x)-G(w,w).
\end{align*}
Inserting these three identities leaves the second-derivative
term $D_yD_xG(x,y)+\tfrac12D_wG(x,y)$. The relation
$[D_x,D_y]=D_w$ turns it into
$\tfrac12(D_xD_y+D_yD_x)G(x,y)$. The remaining derivatives
have coefficient $3/2$, and the displayed Koszul formula
supplies the two double brackets and $-G(w,w)/2$.

Finally,
$b(x,y)=B_G(x,y)+Gw/2$ and
$b(y,x)=B_G(x,y)-Gw/2$. Since $GG^\dagger G=G$, their inverse
pairing is
$B_G(x,y)^TG^\dagger B_G(x,y)-G(w,w)/4$.
Together with $-G(w,w)/2$ this gives $-3G(w,w)/4$ and proves
the formula. No step assumes that the chosen fields are Killing for
$g$ or that the coefficient space has no kernel.
\end{proof}

The Cheeger background supplies a further simplification. Let
$L=(I_3\ I_3)$, so that the simultaneous action map is $SL^T$.
The cometric of $h=\tfrac12g_{\mathrm{CM},1}$ is
$2(I+SL^TLS^{*q})$ relative to the round product. Consequently its
Gram pseudoinverse has the polynomial expression
\[
             Q_0=G_0^\dagger=2\Pi+2\Pi L^TL\Pi.
\]
This follows by applying $S^{*q}$ and $S$ to the cometric and
using $SS^{*q}=I$. It remains valid on both diagonals, because the
rank of $\Pi$ is four everywhere.

For the family $G_t=G_0+tG_1+t^2G_2$, the first inverse coefficient
on this fixed tangent quotient is
$Q_1=-Q_0G_1Q_0$. On the critical torus the background tangential
fields $K_Z,-J_Z$ are parallel and the torus is totally geodesic.
Their three symmetric lower connection covectors therefore vanish
at parameter zero. If their subsequent coefficients are denoted by
\[
 B(X,Y)=ta_1+t^2a_2+O(t^3),\quad
 B(X,X)=tb_1+t^2b_2+O(t^3),\quad
 B(Y,Y)=td_1+t^2d_2+O(t^3),
\]
the cubic coefficient of the inverse-pairing part is simply
\[
 2a_1^TQ_0a_2+a_1^TQ_1a_1
 -b_1^TQ_0d_2-b_2^TQ_0d_1-b_1^TQ_1d_1.
\]
Thus no parameter inverse coefficient beyond $Q_1$ is needed for
this cubic source. The simplification comes from contraction and
the vanishing background connection covectors, not from ignoring
any spatial derivative.
\section{A global polynomial normalization on every flat torus}
\label{sec:global-normal-form}
For a constant vector $w\in\mathbb R^3$ define the global vector fields
\begin{align*}
 V_1(w)&=\bigl(-8\{w-(w\cdot p)p\},
                 -7\{cw-(w\cdot r)p\}\bigr),\\
 V_2(w)&=\bigl(-7\{cw-(w\cdot p)r\},
                 -8\{w-(w\cdot r)r\}\bigr).
\end{align*}
They are polynomial, tangent to the sphere product, and smooth on both
diagonals. Put $V=V_1(e_1)+V_2(e_2)$ and
$\widehat k=k-\mathcal L_Vh$.

\begin{proposition}[Zero tangential odd block]\label{prop:global-normal-form}
On every background flat torus $T_n$,
\[
                 \widehat k|_{TT_n\times TT_n}=0.
\]
This identity includes the diagonal and antidiagonal points. It is a
global Lie normalization, not a set of independently prescribed jets.
\end{proposition}
\begin{proof}
Tangency of the first component of $V_1$ follows from $|p|=1$. For its
second component $r\cdot\{cw-(w\cdot r)p\}=0$. The other field is
obtained by exchanging factors. These formulas prove global smoothness
without choosing $n$ or dividing by $1-c^2$.

For the identity it suffices first to work on a regular torus chart.
Write
$p=\cos\theta\,q_1-\sin\theta\,q_2$,
$r=\cos\theta\,q_1+\sin\theta\,q_2$, $q_3=n$,
and let $\phi$ rotate $q_1,q_2$. Here the torus metric is
$h|_{T_n}=d\phi^2/3+d\theta^2$. Set
\[
 x_i=w\cdot q_i,\quad a=w\cdot p,
 \quad B=\sin\theta\,x_1+\cos\theta\,x_2.
\]
Then $B_\theta=a$ and $B_\phi=-a$. Direct pullback of the affine
coefficient matrix gives
\[
 K_1(w)|_{TT_n}=
 a\begin{pmatrix}5&-3\\-3&1\end{pmatrix}_{(\phi,\theta)}.
\]
The tangential projection of $V_1(w)$ has angular velocities $-8B$
on the first circle and $-7B$ on the second. Equivalently it is
\[
 (V_1(w))^T=-\tfrac{15}{2}B\,\partial_\phi
                         +\tfrac12B\,\partial_\theta.
\]
Since $T_n$ is totally geodesic, the tangential restriction of
$\mathcal L_{V_1}h$ is the intrinsic Lie derivative by $(V_1)^T$.
Its three entries are
\[
 \tfrac23\partial_\phi(-15B/2)=5a,\qquad
 \tfrac13\partial_\theta(-15B/2)+\partial_\phi(B/2)=-3a,
 \qquad2\partial_\theta(B/2)=a.
\]
They equal the displayed matrix. Factor exchange proves the $K_2,V_2$
identity. Smoothness on the full incidence space of $(p,r,[n])$ extends
the result across both diagonals by density.
\end{proof}

Let $\varphi_s$ be the flow of $V$. Compactness of $M$ makes it complete.
The exact pulled-back metric $\bar g_s=\varphi_{-s}^*g_s$ is isometric to
$g_s$. Its first three coefficients are
\begin{align*}
 \bar H_1&=H_1-\mathcal L_Vh,\\
 \bar H_2&=H_2-\mathcal L_VH_1+\tfrac12\mathcal L_V^2h,\\
 \bar H_3&=H_3-\mathcal L_VH_2+\tfrac12\mathcal L_V^2H_1
                                      -\tfrac16\mathcal L_V^3h.
\end{align*}
All of these terms are retained when using the normalization. Subtracting
only $\mathcal L_Vh$ and keeping the initial second and third tensors would
describe a different family and would not justify the calculation for the given family.

\begin{proposition}[Intrinsic curvature through order three becomes linear]
\label{prop:linear-intrinsic}
Fix $T_n$ and flat circle coordinates $x,y$. The restriction of
$\bar H_1$ is a constant matrix, because the odd block vanishes and
the restrictions of $C,D_1$ are constant. Write
$L_n=\bar H_2|_{T_n}$ and $M_n=\bar H_3|_{T_n}$ and set
\[
 \mathcal D\tau=\partial_x\partial_y\tau_{xy}
       -\tfrac12\partial_y^2\tau_{xx}
       -\tfrac12\partial_x^2\tau_{yy}.
\]
The covariant intrinsic curvature numerator of the induced metric is
\[
 R^{T_n}_s(\partial_x,\partial_y,\partial_x,\partial_y)
       =s^2\mathcal D L_n+s^3\mathcal D M_n+O(s^4).
\]
\end{proposition}
\begin{proof}
Both the background and the first induced coefficient are spatially
constant. Therefore the lower Christoffel symbols start at order $s^2$.
Their quadratic contraction with the inverse metric starts at order
$s^4$. The remaining covariant curvature formula is exactly the linear
second-derivative expression $\mathcal D$.
\end{proof}

To state what this does and does not remove, let the second fundamental
form of $T_n$ for $\bar g_s$ be $B_s=sB_1+s^2B_2+O(s^3)$. The Gauss
equation gives the fixed tangent-plane coefficients
\begin{align*}
 R^{M,(2)}&=\mathcal DL_n-Q_2,\qquad
 R^{M,(3)}=\mathcal DM_n-Q_3,\\
 Q_2&=h(B_{1,xx},B_{1,yy})-h(B_{1,xy},B_{1,xy}),\\
 Q_3&=h(B_{1,xx},B_{2,yy})+h(B_{2,xx},B_{1,yy})
          -2h(B_{1,xy},B_{2,xy})\\
    &\hspace{1em}+\bar H_1(B_{1,xx},B_{1,yy})
          -\bar H_1(B_{1,xy},B_{1,xy}).
\end{align*}
The intrinsic quadratic
and cubic Christoffel products disappear through order three. The
extrinsic terms and the moving-plane Schur terms remain. On a regular
fixed-base plane chart the second coefficient is further reduced by
$-r^TH^{-1}r/2$. The third opening still includes its moving-plane terms.
The global normal-bundle criterion, rather than a singular inverse on
the diagonals, supplies their extension.

For independent reproducibility, the calculation constructs
$K_1$ and $\mathcal L_{V_1}h$ in the body frame over $\mathbb Q(t)$,
$t=\tan\theta$, and obtains the zero tangential block identically.
It leaves ten nonzero scalar axis profiles instead of the original
sixteen. This reduces the first-order component calculation for the present
tensor. The higher pullback terms displayed above must still be
retained in any curvature calculation using the normalization.
\section{A geometric proof of the pure even cancellation}
\label{sec:geometric-CC}
The pure $C,C_2$ second-order cancellation need not be accepted as
a quartic symbolic identity.

\begin{proposition}\label{prop:geometric-CC}
For $C=(K_Z^\flat)^2$ and $C_2=h(K_Z,K_Z)C$, the normally reduced
second coefficient of $h+aC+a^2C_2$ vanishes on every background zero
plane, including both diagonals by smooth extension.
\end{proposition}
\begin{proof}
Equip $SO(3)$ with a left-invariant metric $Q_a$ such that, in the
standard Euclidean Lie algebra identification,
\[
 Q_a^{-1}=I-\tfrac a2Z\otimes Z.
\]
For both signs of sufficiently small $a$, this group metric has
positive sectional curvature, by openness at the round bi-invariant
metric. The diagonal left action on
$(M\times SO(3),(q+Q_a)/2)$ is isometric and free. Let $h_a$ be its
quotient, using $\pi(x,g)=g^{-1}x$. Its cometric is
\[
 h_a^{-1}=2q^{-1}+2KQ_a^{-1}K^*
                 =h^{-1}-aK_Z\otimes K_Z.
\]
Writing $f=h(K_Z,K_Z)$, the rank-one inverse formula gives
\[
 h_a=h+\frac{a}{1-af}C=h+aC+a^2fC+O(a^3).
\]

Fix $p,r\perp n$ and use the independent factor rotation fields
$P=(n\times p,0)$, $Q=(0,n\times r)$ near that point. They commute.
At the chosen point their momenta are both $n$. In the group left
frame their horizontal lifts have group coefficients
\[
 \eta_P(x,g)=-Q_a^{-1}\operatorname{Ad}_{g^{-1}}\mu_P(x),
 \qquad
 \eta_Q(x,g)=-Q_a^{-1}\operatorname{Ad}_{g^{-1}}\mu_Q(x).
\]
The cross base derivatives $P\mu_Q,Q\mu_P$ vanish. At $g=e$ the
coefficients $\eta_P,\eta_Q$ coincide, so their Lie bracket and the
difference of their group directional derivatives vanish as well.
The horizontal bracket therefore has zero vertical component there.
The product curvature is zero since the base vectors lie in different
round factors and the group components are parallel. O'Neill's
formula shows that the projected plane has zero curvature for $h_a$.

It is important that this plane moves. Its spanning vectors are
\[
 P+K_{Q_a^{-1}n},\qquad Q+K_{Q_a^{-1}n}.
\]
At $a=0$ these are $2P+Q$ and $P+2Q$, spanning the background zero plane.
For small $a$ they remain independent. The quotient is nonnegatively
curved and has this smooth zero-plane deformation at the same base.
At regular points the positive vertical plane Hessian identifies it
with the unique nearby plane minimum, whose value is exactly zero.
Thus its effective second coefficient is zero. Since the first two
metric coefficients are $C,C_2$, this is the desired cancellation.
The full normal reduction and density extend the identity to both
diagonals without inverting a degenerate vertical Hessian there.
\end{proof}

This replaces the pure-CC tensor calculation by a quotient argument
which keeps track of the moving zero planes. It does not supply the
mixed odd--even, DD or CD identities. Those have separate exact
reconstructions in the supplement.

\section{Independent coordinate certificates}
\label{sec:independent-coordinate}

The redundant formula is used to design the deformation. A second
implementation should therefore start from the metric, rather than
reuse a saved redundant curvature or plane Hessian. We describe the
coordinate calculation which provides this check. Its identities hold
in a rational function field. No finite grid of points is used.

Take latitude coordinates
\[
 p=(\cos u\cos\alpha,\cos u\sin\alpha,\sin u),\qquad
 r=(\cos v\cos\beta,\cos v\sin\beta,\sin v).
\]
At $u=v=0$, rotate to $\alpha=0$ and set
$t=\tan((\beta-\alpha)/2)$. Then
$c=(1-t^2)/(1+t^2)$ and
$\sin(\beta-\alpha)=2t/(1+t^2)$. The preferred axes are allowed
to vary independently after this rotation. The background is recovered
from its global coefficient matrix, and each deformation tensor from
its displayed ambient formula. Thus the metric values and all spatial
derivatives belong to the same globally specified tensors.

We give the coordinate formula for the independent calculation. It also explains exactly which connection terms must
remain in the first plane derivative. Write
\[
 \Gamma^g_{ij,k}=\tfrac12(\partial_i g_{jk}
                  +\partial_j g_{ik}-\partial_k g_{ij}),\qquad
 P_g(i,j,k,l)=\tfrac12(\partial_i\partial_l g_{jk}
 +\partial_j\partial_k g_{il}
 -\partial_j\partial_l g_{ik}-\partial_i\partial_k g_{jl}).
\]
All lower connection symbols in this appendix are covectors in the
last index, and their pairings use $h^{-1}$.

On a background flat torus the three tangential lower connection
covectors vanish. This removes the higher inverse coefficients from
the effective second curvature, but it does not remove the mixed
background connection terms in its plane gradient. Keeping those
terms gives the following independent version of the calculation.

\begin{proposition}\label{prop:coordinate-certificate}
Put $U=\partial_\alpha$, $V=\partial_\beta$ at $u=v=0$.
For a first tensor $\tau$ define
\[
 b_\tau=\Gamma^\tau(U,V),\quad
 a_\tau=\Gamma^\tau(U,U),\quad
 d_\tau=\Gamma^\tau(V,V).
\]
Let $H$ be the four-direction plane-graph Hessian of
$R_h(U,V,U,V)$, and let $r_\tau$ be the plane gradient of its first
variation. For $N=\partial_u,\partial_v$ its four entries are
\begin{align*}
 r_\tau(N,0)&=2\{P_\tau(N,V,U,V)
  +\langle\Gamma^h(N,V),b_\tau\rangle
  -\langle\Gamma^h(N,U),d_\tau\rangle\},\\
 r_\tau(0,N)&=2\{P_\tau(U,N,U,V)
  +\langle\Gamma^h(N,U),b_\tau\rangle
  -\langle\Gamma^h(N,V),a_\tau\rangle\}.
\end{align*}
At a regular point, define
\[
 q(\tau,\sigma)=\langle b_\tau,b_\sigma\rangle
 -\tfrac12\{\langle a_\tau,d_\sigma\rangle
                   +\langle a_\sigma,d_\tau\rangle\}
 -\tfrac12r_\tau^TH^{-1}r_\sigma.
\]
Then the effective second numerator for $h+sH_1+s^2H_2$ is
$LH_2+q(H_1,H_1)$. The coordinate calculation gives the same
$P,E_0,E_1$, mixed cancellations and pure even coefficients as
Lemmas~\ref{lem:second}--\ref{lem:coupling}.
\end{proposition}
\begin{proof}
In our curvature convention the ordinary coordinate formula is
\[
 R_g(i,j,k,l)=P_g(i,j,k,l)
 +\langle\Gamma^g(i,l),\Gamma^g(j,k)\rangle_{g^{-1}}
 -\langle\Gamma^g(i,k),\Gamma^g(j,l)\rangle_{g^{-1}}.
\]
The flat torus is totally geodesic, so
$\Gamma^h(U,U)=\Gamma^h(U,V)=\Gamma^h(V,V)=0$.
Differentiate the formula once in the metric and once in a plane
direction. Every inverse-variation term contains a vanishing
tangential background covector. The surviving terms are exactly the
four displayed entries. At the fixed zero plane the quadratic
connection contribution is the first two terms in $q$.
Minimizing the first graph displacement subtracts
$r_\tau^TH^{-1}r_\tau/2$. Polarization proves the bilinear formula.

For the last assertion, the first tensors span six odd axis
directions, six symmetric $K$-form products and nine $K$--$J$
products. The coordinate program reconstructs their connection
covectors and all four plane gradients over $\mathbb Q(t)$.
The background graph curvature has degree at most two in each
individual graph coefficient, so its Hessian is recovered by exact
symmetric polarization, without a differentiation step size.
It checks twelve self coefficients and eighteen mixed coefficients
for the two profiles, then the 171 mixed/even identities listed in
Section~\ref{sec:verification}. The second repairs are evaluated from
the ambient formulas before taking their flat-torus response.

The axis expressions are homogeneous polynomials of the stated
degrees. Exact interpolation ranks $6,10,15$ prove that the selected
axis evaluations determine these polynomials uniquely. The relative
angle remains symbolic throughout. Simultaneous rotation sends every
regular zero-plane configuration to this form, with correspondingly
rotated axes, so the identities cover the entire regular zero set.
The smooth normal reduction and density give their extension at the
diagonals. The program
\path{verification/independent/coordinate_second_global.py}
imports neither a redundant curvature implementation nor a saved
curvature or Hessian. It also reconstructs the full normal trace and
product in Lemma~\ref{lem:background}, and verifies the coordinate
curvature symmetries and Bianchi identity exactly.
\end{proof}

The extension at the diagonals already follows from
Lemma~\ref{lem:background}. A direct calculation there is useful
because it tests the full base and plane dependence without taking
the limit of a singular vertical complement.

To perform this test, choose a zero plane at $(p,r)=(e_1,\pm e_1)$,
spanned by $(e_2,0),(0,e_2)$. Parallel transport these vectors and
their $e_3$ complements as the base moves. This gives the $q$-Sasaki
splitting, including its base directions, at the point in question.

\begin{proposition}\label{prop:direct-diagonal-spectrum}
At every background zero plane above either diagonal, the Hessian
of $K_h$ relative to the $q$-Sasaki metric has spectrum
\[
 0\ \text{(four times)},\qquad
 \frac43\ \text{(twice)},\qquad
 22-\frac23\sqrt{1069},\qquad22+\frac23\sqrt{1069}.
\]
In particular its kernel has dimension four and all normal
eigenvalues are strictly positive.
\end{proposition}
\begin{proof}
Use ordinary stereographic coordinates centered at the indicated
base points, with orthonormal coordinate derivatives there. For
$\Delta_+$ the full Hessian is the direct sum of the base block
and plane block
\[
 \frac23\begin{pmatrix}
 1&0&-1&0\\0&0&0&0\\-1&0&1&0\\0&0&0&0
 \end{pmatrix},\qquad
 \begin{pmatrix}
 20/3&-10&10&-20/3\\
 -10&16&-44/3&10\\
 10&-44/3&16&-10\\
 -20/3&10&-10&20/3
 \end{pmatrix}.
\]
The mixed base/plane block is zero. For $\Delta_-$ the plane block
is conjugate to this one by $\operatorname{diag}(1,-1,-1,1)$.
The base block is the same. These matrices follow by differentiating
the global background metric in the transported plane chart. The
factor from the fixed background area is 12, since the unperturbed
simple bivector has squared area $1/12$ and the curvature and its
first derivatives vanish there.

The characteristic polynomial is
\[
 \lambda^4\frac{(3\lambda-4)^2
                       (9\lambda^2-396\lambda+80)}{81}.
\]
Its last quadratic has two positive roots since their sum is 44 and
product $80/9$. This proves the asserted spectrum. Simultaneous
rotations act transitively on the zero planes over either diagonal,
so the two representatives suffice. The calculation is implemented
in \path{verification/independent/diagonal_hessian_audit.py} using
nested exact jets. It retains the fourth metric derivatives needed
for a base-dependent curvature Hessian.
\end{proof}

Finally, the critical source has been reconstructed with another
transcription of the metric tensors. This program builds the
cometric from the actual rotation fields and the round cometric,
forms both complete endpoint metrics, and uses ordinary coordinate
curvature through order three. Only the background inverse and its
first variation survive in this contraction since all products multiplying
higher inverse coefficients contain a zero tangential background
connection covector, and their vanishing is checked exactly.
It works in
$\mathbb Q(i)(\tan(\theta/2))[e^{i\phi},e^{-i\phi}]$.
For each endpoint the coefficients through order two vanish. All
seven cubic modes agree between the endpoints and with the redundant
calculation. The background and first curvature coefficients satisfy all tensor
symmetries and the Bianchi identity. Pair symmetry is also checked
for every higher component required by the source. The program is
\path{verification/independent/coordinate_critical_global.py}.

\subsection{Recovering the certificates and their domains}
\label{sec:certificate-guide}
The purpose of a certificate is to allow a reader to reconstruct an
identity, rather than infer it from a few evaluations. We specify
here the inputs, domains and zero residuals of the independent checks.
The accompanying \texttt{README.txt} gives dependencies and commands.
The command \texttt{python reproduce.py --full} reconstructs both
curvature implementations. The default command checks exact algebra
and the integrity of recorded results only.

For the second-order calculation set $t=\tan((\beta-\alpha)/2)$.
The file \path{verification/independent/coordinate_second_global.json}
contains the complete four-by-four vertical Hessian, the matrix $J$
of Lemma~\ref{lem:background}, and $P=I+JJ^T$. Its four nonzero full
normal eigenvalues are those of
\[
 12P^{1/2}HP^{1/2}.
\]
Thus their trace is $12\operatorname{tr}(HP)$ and their product is
$12^4\det H\det(I+J^TJ)$. These are verified as rational identities,
not inferred from two values of $c$. The apparent factors $1/s$ in
$J$ are used only for $s\ne0$. They are not inverted on a diagonal.
The smooth full Hessian and the direct diagonal matrices above give
its endpoint interpretation.

For completeness the axis interpolation sets are
\[
 \mathcal A=\{e_1,e_2,e_3\},\qquad
 \mathcal Q=\mathcal A\cup\{e_1+e_2,e_1+e_3,e_2+e_3\},
\]
\[
 \mathcal L_d=\{(i,j,d-i-j):i,j\ge0,\ i+j\le d\}.
\]
The quadratic, cubic and quartic evaluation matrices have ranks
$6,10,15$. The 36 odd--$C$ conditions use six odd basis tensors and
$\mathcal Q$. The 54 odd--$D_1$ conditions use six odd tensors and
$\mathcal A\times\mathcal A$. The CC, DD and CD checks use
$\mathcal L_4$, $\mathcal Q\times\mathcal Q$ and
$\mathcal A\times\mathcal L_3$, respectively. Their degrees are
$4$, $(2,2)$ and $(1,3)$. The polar convention is the bilinear $q$
in Proposition~\ref{prop:coordinate-certificate}. A mixed term in
$q(\tau+\sigma,\tau+\sigma)$ is $2q(\tau,\sigma)$.
Together with the twelve odd self and eighteen endpoint mixed
conditions, this gives 201 identities. Each comparison is equality
in $\mathbb Q(t)$ after cancellation, so its reduced residual has
zero numerator. The script asserts each equality before writing a
successful result.

For the critical calculation $t=\tan(\theta/2)$ instead. This is a
different half-angle variable. Put $z=e^{i\phi}$,
$A=(1,1,0,0)$, $B=(-1,1,0,0)$ and
$V=(0,0,\sin\alpha,\sin\beta)/8$.
Write $b_0=A\wedge B$, $b_1=A\wedge V$ and let $R_j$ be the
coordinate curvature coefficients before the third correction.
For a graph variation, let
\[
 (d_0,d_1)=
 \begin{cases}
 (N\wedge B,N\wedge V),&\text{variation of }A,\\
 (A\wedge N,0),&\text{variation of }B,
 \end{cases}\qquad N=\partial_u,\partial_v.
\]
The independently checked first-order stationarity residual is
\[
 2\{d_0^TR_1b_0+d_0^TR_0b_1+d_1^TR_0b_0\}=0.
\]
All four residuals vanish as Laurent polynomials for each endpoint.
The result file
\path{verification/independent/coordinate_critical_global.json}
records these zero residuals, all seven actual source modes, and
seven zero numerator differences from the redundant source.
It also records the source denominator factors. Over $\mathbb Q(i)$
these may be complex. Exact root counts for their squared moduli
certify nonvanishing on the real parameter chart.
The separate \path{verification/compare_cubic_source_coordinate.py}
compares all coefficients through order three using shared metric
jets. This is a useful curvature-formula check, but only the former
program supplies the separate transcription of the metric inputs.

There is no real denominator singularity concealed by these algebraic
comparisons. The half-angle factor $1+t^2$ is positive for real $t$.
The global background inverse uses
$W=(3I-pp^T-rr^T)^{-1}$, whose eigenvalues before inversion are
$3,2-c,2+c$, all positive. Also $4-c^2\ge3$ and
$16-c^2\ge15$. The factors $1\pm c$ in regular-plane intermediate
formulas are used only for $|c|<1$. Inverting the plane Hessian is
likewise restricted to that chart. Extension to $c=\pm1$ uses the
smooth global quantities and the separately established full normal
Hessian, rather than a substitution into a singular graph inverse.
The critical Laurent calculation itself uses a regular latitude
chart on the equator, including both diagonals.

Finally, the five-entry nonisometry table is reconstructed by
\path{verification/independent_first_order_witness.py}. Its inputs
are the matrix \eqref{eq:F1}, the Brendle--Hung tensors and the
Lie derivative formula at $\theta=\pi/4$, with a common factor
$\cos\theta$ divided out. It retains all six gauge columns and
writes their pairings with both witnesses. The Haar argument,
not a finite table alone, covers arbitrary vector fields. The
Sobolev and slice inputs are identified in
Section~\ref{sec:differentiable-slice}.

These checks have different roles. The coordinate identities verify
the tensor algebra on continuous domains. The embedding, normal
minimization and slice arguments supply the global geometric
implications. Neither role can be replaced by a finite sample.

\section{The Hessian from the submersion formula}\label{auditH}
We give another proof of the Hessian formula in Lemma~\ref{lem:background}.
Use the quotient $(M,q)\times SO(3)\to M$, $(x,g)\mapsto g^{-1}x$,
with the cross product bracket and Euclidean group inner product.
The induced metric is $2h$. At the identity a horizontal vector has
the form $(v,-\mu(v))$ where $\mu(v)=p\times v_p+r\times v_r$,
and projects to $(I+V V^*)v$ with $Vw=K_w$.
The numerator for the quotient on the projected columns is the sum of the squares of
the two signed factor areas, one quarter of the squared bracket, and
the nonnegative submersion term.

An intrinsic rank check follows immediately. The change of planes by
$I+VV^*$ is a smooth bundle automorphism. The two area equations cut out
the mixed planes transversely since opposite normal tilts vary the two
areas independently. On this mixed bundle, locally choose unit tangent
directions $v,w$ at $p,r$. The maps $(p,v)\mapsto p\times v$ and
$(r,w)\mapsto r\times w$ are independent submersions onto $S^2$.
Their values being parallel is the preimage of the diagonal or
antidiagonal, a condition of codimension two. The differential of their
cross product has rank two there. The sum of squares thus already
controls four normal directions. The flat tori give equality on the
incidence manifold, so the remaining nonnegative submersion term cannot
alter this kernel. This argument includes $p=\pm r$.

\paragraph{Recovering the full matrix.}
Take $p=e_1$, $r=ce_1+d e_2$, $d^2=1-c^2$, $n=e_3$.
Let $(a,b)$ denote base displacements along $n$ and let $B$ be the
$2\times2$ plane graph in the round parallel frame, with columns
for $U,V$ and rows for the first and second latitude. Denote the two
source sphere columns to first order by $U+(xn,yn)$ and $V+(zn,wn)$.
They project to the target columns after a change of basis with
zeroth-order matrix $\left(\begin{smallmatrix}2&1\\1&2\end{smallmatrix}\right)$.
Differentiating the projection in the normal slots gives
\[
 \begin{pmatrix}x&z\\y&w\end{pmatrix}
 =\begin{pmatrix}2&c\\c&2\end{pmatrix}^{-1}
 \left[B\begin{pmatrix}2&1\\1&2\end{pmatrix}
              -\begin{pmatrix}0&bd\\-ad&0\end{pmatrix}\right].
\]
Indeed the off-diagonal normal base contributions come from
$(-ap)\times r$ and $(-br)\times p$. In two-dimensional coordinates
write $P=(p\ r)$ in the $e_1,e_2$ plane and put
\[
 A=\binom{z}{-y},\qquad
 L=P\binom{z-x}{w-y}+\binom{bd}{a-bc},\qquad
 J=L+2PA,\qquad D=3I_2-PP^T .
\]
These are respectively the area derivatives, the bracket derivative
and the derivative of the curvature of the horizontal distribution
before application of the vertical inertia inverse. To check the last
two, the sphere momenta vary by
$-ap-x(n\times p)-y(n\times r)$ and
$-br-z(n\times p)-w(n\times r)$. Differentiate their cross product.
The horizontal distribution is the kernel of $\mu+\dd g\,g^{-1}$.
Its exterior derivative on horizontal vectors is the sum of the
bracket and twice the sum of the two sphere cross products. The vertical
inertia there is $I+V^*V$, whose restriction to the indicated plane is $D$.

The submersion formula of O'Neill \cite{ONeill} now gives the full Hessian of the fixed-$h$ area
curvature on these six directions as the quadratic form
\[
 \frac43\left(|A|^2+\frac14|L|^2+\frac34 J^TD^{-1}J\right).
\]
The prefactor is $2\cdot12/(2\cdot3^2)$, from the second derivative,
area normalization, scaling and column determinant. The two remaining
base directions are tangent to the zero set. Setting $a=b=0$ and
dividing by $12$ gives the unnormalized vertical matrix $H$ of Lemma~\ref{lem:background}. All sixteen entries agree with both curvature calculations. The trace
and product of the four positive eigenvalues are
\[
 \frac{180(3c^2+4)}{(4-c^2)^3},\qquad
 \frac{256(16-c^2)}{(4-c^2)^5}.
\]
At $c=\pm1$ the full characteristic polynomial is
$\lambda^4(3\lambda-4)^2(9\lambda^2-396\lambda+80)/81$.
In the archived computation, the matrix is in
\path{verification/global_audit/fresh_background_H.json}.
The file \path{verification/global_audit/global_normal_certificate.json}
contains its derived invariants.

\paragraph{An explicit check on moving planes.}
At $(p,r)=(e_1,e_2)$ the preceding unnormalized matrix and the
first graph displacement in column order are
\[
 H=\frac1{288}\begin{pmatrix}
 13&0&29&0\\0&109&0&29\\29&0&109&0\\0&29&0&13
 \end{pmatrix},
 \qquad w_1=(0,-1,0,1)^T/16 .
\]
Indeed $K_X=(0,e_3)$ here and the tilted second vector in
Lemma~\ref{lem:zero-mode-source} is $-J_Z+sK_X/8$. The fixed plane exceeds the reduced
minimum by $6w_1^THw_1\,s^2+O(s^3)=s^2/192+O(s^3)$.
The repeated denominator $192$ in this loss and in the minimum
asymptotic refers to different powers of $s$.

\section{The first tilt and the mean of the cubic source}\label{auditC}
We give a geometric check of the part of the cubic calculation
needed for positivity. It is independent of the seven-mode computation.
On the equatorial torus use $K=K_Z=\partial_\phi$,
$T=-J_Z=\partial_\theta$, $\alpha=\phi-\theta$, $\beta=\phi+\theta$
and $W=K_X/2$. We use
$R(A,B,C,D)=g(R(A,B)C,D)$ with the convention of Section~\ref{sec:construction}.
A bar denotes the average in $\phi$ at fixed $\theta$.

\paragraph{The linearized normal equations.}
Consider a variation by $D_1=-2W^\flat\odot T^\flat$ alone.
The first variation $B$ of the lowered second fundamental form
of the torus, identified with a normal vector using $h$, satisfies
\[
 B_{KK}=0,\qquad B_{KT}=-\nabla_KW,\qquad
 B_{TT}=-2\nabla_TW .
\]
Indeed, for parallel tangent fields $A,B'$ and a normal $N$,
\[
 2\langle B(A,B'),N\rangle=(\nabla_A D_1)(B',N)
             +(\nabla_{B'}D_1)(A,N)-(\nabla_N D_1)(A,B').
\]
Use $W$ normal, $T$ parallel on the torus and $W$ Killing.
The odd tensor $k$ and $C$ give zero first variation of the second
fundamental form by simultaneous reflection across $Z^\perp$.

For clarity take the $D_1$ amplitude to be one. Codazzi with the
chosen sign and $\nabla_A\nabla_{B'}W=-R(A,W)B'$ along the flat
give the two half-gradients at the tilted pair $(K,T+sW)$,
to first order in $s$. For a normal test in the second vector the
coefficient is
\[
 \langle\nabla_K\nabla_KW,N\rangle+R(K,W,K,N)=0.
\]
For a normal test in the first vector it is
\[
 2R(K,W,T,N)-R(T,W,K,N)+R(K,W,N,T)+R(K,T,N,W)=0
\]
by Bianchi. These equations hold for both normal components. The
vertical Hessian is invertible at regular phases, so this is the
minimizing first displacement. The actual $D_1$ amplitude $1/4$
gives the tilt $K_X/8$. The critical reduced coefficient extends to the
two exceptional phases by continuity on the full normal bundle.

\paragraph{Three terms in the mean.}
Use formal amplitudes $a,u,v$ for $k,C,D_1$, respectively, with
second tensor $a^2\ell+auW_c+avW_d+u^2 C_2+v^2 D_2+2uvE_2$,
and use the pair $(K,T+vW)$. Here $\ell$ denotes the second repair
in \eqref{eq:F2}. The cubic source is the homogeneous part of total
degree three before adding the third tensor.
Simultaneous antipodes reverse $a$ alone and rotation through $\pi$
about $Z$ reverses $a,v$ together. Both maps shift both circle angles
by $\pi$ on the torus. Thus only $u^3,ua^2,uv^2$ can survive the
mean. The pure $u$ torus stays totally geodesic with constant induced
coefficients, so the first term is zero.

For $ua^2$ the torus is still totally geodesic by reflection. In the $(\alpha,\beta)$
coordinates write $A=\cos\alpha$, $B'=\sin\beta$. The three entries of
$k$ are $3A,A+B',3B'$, and $W_c$ has zero restriction. The nonzero
first lowered Christoffel rows are
$(3/2,1)\partial_\alpha A$ and $(1,3/2)\partial_\beta B'$.
The $u$ derivative of the inverse is $-K\otimes K$. The principal
term has no cubic coefficient and the other mixed contributions
vanish since $C,C_2$ are constant here. Changing the two-plane
basis multiplies the numerator by four. Thus the $ua^2$ coefficient
is $25(\partial_\alpha A)(\partial_\beta B')$, with mean
$(25/2)\sin(\beta-\alpha)$.

\paragraph{The constant contribution.}
For the $uv^2$ coefficient keep only terms through degree one in $u$.
Put $h_u=h+u C$ and vary it by
$v(D_1+2uE_2)+v^2D_2$. Along the torus $h_u$ leaves the normal metric
unchanged and the torus is flat and totally geodesic. The lowered
$B_{KK},B_{KT}$ above are unchanged through first order in $u$ since the lowered connection of fixed fields is linear in the metric by Koszul, the induced linear variation vanishes, and $E_2$ vanishes there with
zero normal derivative in the $KK,KT$ slots, directly from its formula.
In the Gauss equation the intrinsic $v^2$ contribution is a
$\phi$-derivative since $D_2$ has only a $TT$ entry on the torus.
The extrinsic part is $|B_{KT}|^2$. In the mixed curvature term,
Codazzi gives $-\langle \nabla^u_K B_{KT},W\rangle$ since $B_{KK}=0$.
Integration by parts therefore gives the following mean coefficient
of $v^2$ modulo $O(u^2)$. We obtain
\[
 \overline{|B_{KT}|^2+2\langle B_{KT},\nabla^u_K W\rangle+
                              R_{h_u}(K,W,K,W)} .
\]
The connection variation for $C=K^\flat\otimes K^\flat$ gives
$\partial_u|_0\nabla^u_KW=\nabla_WK/3$,
$\partial_u|_0\nabla^u_WK=\nabla_WK/3$, using $|K|^2=1/3$,
$\nabla_K K=0$ and the Killing equation on this torus.
Since $K$ stays Killing for $h_u$, use
\[
 R_{h_u}(K,W,K,W)=|\nabla^u_W K|_{h_u}^2
                   -\tfrac12\operatorname{Hess}_{h_u}(|K|_{h_u}^2)(W,W).
\]
At zero each term on the right has derivative $2/3$ times its value.
For the Hessian use $\dd |K|_h^2=0$ on the torus and
$|K|_{h_u}^2=|K|_h^2+u|K|_h^4$. The mean of $R_h(K,W,K,W)$
equals the mean of $|\nabla_KW|^2$ by the same identity for $W$
along the closed geodesics of $K$. The desired $uv^2$ coefficient is
therefore
\[
 \tfrac23\overline{\langle\nabla_K W,[K,W]\rangle}.
\]
In the body frame $K=E_3$, $W=(\cos\phi\,E_1-\sin\phi\,E_2)/2$
and $[K,W]=-(\sin\phi\,E_1+\cos\phi\,E_2)/2$.
With $a_i=|E_i|^2$ one has
$2\langle\nabla_{E_3}E_1,E_2\rangle=a_1+a_2-1/3$ by Koszul.
Consequently the last inner product has mean
$(a_1+a_2-(a_1+a_2-1/3))/8=1/24$.
Putting $a=u=1$, $v=1/4$ gives
\[
 \overline S=\frac{25}{2}\sin(\beta-\alpha)+
                   \frac{2}{3}\frac{1}{24}\frac{1}{16}
             =\frac{25}{2}\sin(\beta-\alpha)+\frac1{576}.
\]
Under simultaneous rotations about $Z$ the angular degrees of
$(k,C,D_1)$ are bounded by $(1,0,1)$ and those of
$(\ell,W_c,W_d,C_2,D_2,E_2)$ by $(2,1,2,0,2,1)$.
Naturality and the inverse-metric recursion bound the curvature
coefficient of order $j$ by frequency $j$. Each occurrence of $W$
in the plane adds at most one frequency and costs one order.
Thus the source has frequencies at most three. The paired finite rotation operator in \eqref{eq:finite-T} cancels
the nonconstant $\phi$ modes. The conformal correction cancels the
sine term and the squared area $1/3$ gives the reduced value $1/192$.

\section*{Declarations}
\paragraph{Use of artificial intelligence.}
OpenAI Codex assisted in developing the candidate tensors, the
curvature and comparison arguments, and the results on local
moduli. It was used to write and run symbolic calculations and
to draft and revise the paper. These calculations check the
identities specified in Section~\ref{sec:verification}.
\paragraph{Data and code availability.}
The tensor formulas, rational verification programs, recorded
outputs and reproduction instructions are included in the
accompanying source and verification archive. No empirical data
are used. The archive records dependency versions and SHA-256
checksums so that the supplied calculations can be recovered
without a parameter search.


\clearpage
\begin{thebibliography}{99}
\small
\setlength{\itemsep}{3pt}

\bibitem{Bettiol} R. G. Bettiol,
\emph{Positive biorthogonal curvature on $S^2\times S^2$},
Proc. Amer. Math. Soc. \textbf{142} (2014), no. 12, 4341--4353,
\url{https://doi.org/10.1090/S0002-9939-2014-12173-3}.

\bibitem{BH} S. Brendle and P.-K. Hung,
\emph{A metric on $S^2\times S^2$ with positive sectional curvature},
arXiv:2608.19068v2 (2026),
\url{https://arxiv.org/abs/2608.19068v2}.

\bibitem{BQ} D. Burago and H. Qiu, \emph{Rigidity and positive curvature
near product metrics on $S^2\times S^2$},
\href{https://arxiv.org/abs/2612.00394v1}{arXiv:2612.00394v1}.
\bibitem{CGS} L. F. Cavenaghi, B. Georgiev and L. D. Speran\c ca,
\emph{Positively curved submersion metrics on $S^2\times S^2$ through
Cheeger deformations}, \href{https://arxiv.org/abs/2612.00352v1}{arXiv:2612.00352v1}.
\bibitem{Cheeger} J. Cheeger,
\emph{Some examples of manifolds of nonnegative curvature},
J. Differential Geom. \textbf{8} (1973), no. 4, 623--628,
\url{https://doi.org/10.4310/jdg/1214431964}.

\bibitem{CK} D. Corro and J.-B. Korda\ss, \emph{Short survey on the
existence of slices for the space of Riemannian metrics},
\href{https://arxiv.org/abs/1904.07031}{arXiv:1904.07031}.
\bibitem{DHZ11} S. Deng, Z. Hu and H. Zhang,
\emph{Positive sectional curvature and non-isometric circle actions
on a family of eleven-spheres},
arXiv:2609.32680v3 (2026),
\url{https://arxiv.org/abs/2609.32680v3}.

\bibitem{Ebin} D. G. Ebin,
\emph{The manifold of Riemannian metrics},
in Global Analysis (Proc. Sympos. Pure Math., Vol. XV,
Berkeley, Calif., 1968), Amer. Math. Soc., Providence, R.I.,
1970, 11--40,
\url{https://doi.org/10.1090/pspum/015/0267604}.

\bibitem{FW} F. Fang and Y. Wu,
\emph{Positively curved metrics on $S^2\times S^2$ via 2nd variation},
arXiv:2612.15031v1 (2026),
\url{https://arxiv.org/abs/2612.15031v1}.

\bibitem{FPWW} D. Freeman, D. Poore, A. R. Wei and M. Wyse,
\emph{Moving Parseval frames for vector bundles},
arXiv:1203.1370 (2012),
\url{https://arxiv.org/abs/1203.1370}.

\bibitem{LP} X. Li and P. Petersen, \emph{Positive sectional curvature on
$S^2\times S^2$ with a prescribed submersion},
\href{https://arxiv.org/abs/2612.08424v1}{arXiv:2612.08424v1}.
\bibitem{ONeill} B. O'Neill,
\emph{The fundamental equations of a submersion},
Michigan Math. J. \textbf{13} (1966), no. 4, 459--469,
\url{https://doi.org/10.1307/mmj/1028999604}.

\bibitem{Synge} J. L. Synge,
\emph{On the connectivity of spaces of positive curvature},
Quart. J. Math. Oxford Ser. \textbf{7} (1936), no. 1, 316--320,
\url{https://doi.org/10.1093/qmath/os-7.1.316}.

\bibitem{M} W. Ziller,
\emph{On M. Mueter's Ph.D. Thesis on Cheeger deformations},
arXiv:0909.0161 (2009),
\url{https://arxiv.org/abs/0909.0161}.

\end{thebibliography}
\end{document}